\documentclass[review]{elsarticle}
\usepackage{amsmath}
\usepackage{mathdots}
\usepackage{hyperref}
\usepackage{latexsym,amsfonts,amssymb}
\usepackage{bbm}
\usepackage[top=3.2cm,bottom=2.2cm,left=2.5cm,right=2.5cm]{geometry}
\usepackage{amsthm}
\usepackage{color}
\usepackage{hyperref}

\hypersetup{
  colorlinks=true,
  citecolor=blue,
  linkcolor=red,
  urlcolor=green}

\usepackage{enumitem}

\allowdisplaybreaks[4]

\newtheorem{thm}{\quad \ \ Theorem}[section]

\newtheorem{lem}[thm]{\quad \ \ Lemma}

\numberwithin{equation}{section}

\journal{} 
\makeatletter
\def\ps@pprintTitle{%
   \let\@oddhead\@empty
   \let\@evenhead\@empty
   \def\@oddfoot{}%
   \let\@evenfoot\@oddfoot}
\makeatother

\begin{document}
\begin{frontmatter}

\title{Quenched $L^\alpha$ convergence rates for a supercritical multi-type branching process in random environments}
\author{Sheng Xiao$^{a,b}$\corref{myauthor}}
\cortext[mycorrespondingauthor]{Corresponding author}
\ead{xiaos\_2019@163.com}
\author{Yushao Wei$^{a,b}$}
\ead{weiys22@163.com}
\author{Yingqiu Li$^{a,b\ast}$}
\ead{liyq-2001@163.com}

\address{$^{a}$School of Mathematics and Statistics, Hunan First Normal University, Changsha 410205, Hunan, China\\
$^{b}$Hunan Provincial University Key Laboratory for Big Data Analysis and Application, Changsha 410205, Hunan, China}

\begin{abstract}
We consider a supercritical multi-type branching process in an independent and identically distributed random environment. For the fundamental martingale introduced by Grama, Liu and Pin [\textit{Ann. Appl. Probab.}, 2023, 33: 1013-1051], we establish logarithmic moment conditions ensuring quenched $L^\alpha$ convergence for $\alpha>1$ and show that these conditions are also necessary under the Furstenberg-Kesten condition. We then prove that the convergence rate is exponential and identify its critical value. Furthermore, we investigate the naturally normalized population components and prove that they converge exponentially in quenched $L^\alpha$ to the same limit as the martingale. We also show that their quenched $L^\alpha$ convergence rates do not necessarily coincide with that of the martingale. In particular, we give a range of exponential rates at which the martingale converges, while the normalized population components fail to converge simultaneously.
\end{abstract}

\begin{keyword}
multi-type branching processes \sep products of random matrices \sep random environment \sep quenched moments \sep $L^\alpha$ convergence rates
\MSC[2010] 60J80; 60K37
\end{keyword}
\end{frontmatter}

\section{Introduction}

Multi-type branching processes have attracted extensive attention and have yielded significant results in both theory and applications; see, for example, \cite{ASY2023,JL2023,MT2005,Mode1971,YY2009}. In many practical applications, such systems are influenced by environmental factors. In these settings, classical multi-type branching process models are insufficient to capture the effects of environmental variability, and incorporating a random environment enables the construction of models that better reflect real world dynamics.

The introduction of a random environment constitutes a significant advancement in the theory of branching
processes. In this framework, the reproduction law varies according to a random environment indexed by
time, rather than remaining constant as in the classical Galton-Watson process. This extension enables the
model to more accurately capture real world phenomena and has led to substantial progress both theoretically
and practically. The first fundamental results on branching processes in random environments were established by Athreya and Karlin \cite{AK1971a, AK1971b}. Since then, a systematic theoretical framework has been developed for single-type branching processes in random environments; see, for instance,  \cite{BD2022,GLM2023,HL2014,LLGW2014,LZLX2025,WLLL2017}. Inspired by these works, increasing attention has been devoted to multi-type branching processes in random environments (MBPRE), leading to a number of advances; see, for example, \cite{Cohn1989,Dyakonova2013,LPP2018,PP2018,VD2018,VW2018}. Early work primarily focused on the rate of convergence of survival probabilities in the critical and subcritical regimes. More recently, increasing attention has been devoted to the asymptotic behavior of the population size in the supercritical case. Grama, Liu, and Pin \cite{GLP2023} established a Kesten-Stigum type theorem in independent and identically distributed (i.i.d.) random environments. This result has recently been extended to stationary ergodic environments \cite{GLN2026}. The Kesten-Stigum type theorem provides a bridge between products of random matrices and a MBPRE. Building on this result, several interesting limit theorems have been investigated, including Berry-Esseen type bounds, Cram\'{e}r type moderate deviation expansions and precise large deviations (see \cite{GLP2020a, GLP2020b, GLN2024a}). In this paper, we consider two normalized processes: the fundamental martingale introduced in \cite{GLP2023} and the naturally normalized population components. We investigate their moment convergence and the corresponding rates of convergence.

Let $Z_n=(Z_n(1), \cdots, Z_n(d)), n \geq 0$, denote a $d$-type branching process in an i.i.d. random environment $\xi=(\xi_n)_{n\geq0}$. For each $i\in\{1,\cdots,d\},$
let $(Z_n^i)_{n \geq 0}$ denote the process $(Z_n)_{n \geq 0}$ starting from one initial particle of type $i$, that is, $Z_0=e_i$, where $e_i$ is the vector with 1 in the $i$-th entry and 0 elsewhere. Denote by $\mathcal{M}_d(\mathbb{R})$ the set of $d \times d$ real matrices, and equip $\mathbb{R}^d$ with the $L^1$-norm $\|\cdot\|$. Let $M_n \in \mathcal{M}_d(\mathbb{R})$ be the random matrix of the conditioned means of the offspring distribution of $n$-th generation given the environment, with $(i, j)$-th entry
$$
M_n(i, j)=\mathbb{E}_{\xi}\left[Z_{n+1}(j) \mid Z_n=e_i\right], \ \ 1\leq i,j\leq d,
$$
where $\mathbb{E}_{\xi}$ denotes the conditional expectation given the environment $\xi$. Define the matrix product $M_{0, n}= M_0 \cdots M_n$. Assume that the MBPRE $(Z_n^i)_{n \geq 0}$ is supercritical, in the sense that
\begin{equation}\label{EQ6}
\gamma:=\lim _{n \rightarrow+\infty} \frac{1}{n} \mathbb{E} \log \left\|M_{0, n-1}\right\|>0,
\end{equation}
where $\left\|M_{0, n-1}\right\|$ is the $L_1$-norm of the matrix $M_{0, n-1}$. Under the following Furstenberg-Kesten condition:

$(\mathbf{A})$ There exists a constant $D>1$ such that
\begin{equation}\label{eq52}
1 \leq \frac{\max _{1 \leq i, j \leq d} M_0(i, j)}{\min _{1 \leq i, j \leq d} M_0(i, j)} \leq D,
\end{equation}
Grama, Liu, and Pin \cite{GLP2023} proved that for all $1\leq i,j\leq d,$
\begin{equation}\label{EQ50}
\frac{Z_n^i(j)}{\mathbb{E}_{\xi} Z_n^i(j)}=\frac{Z_n^i(j)}{M_{0, n-1}(i, j)} \rightarrow W^i \quad \text { in probability under} \   \mathbb{P},
\end{equation}
where $W^i$ is a non-negative random variable independent of $j$; moreover, $W^i$
is non-degenerate for all $i$ if and only if
\begin{equation}\label{eq58}
\mathbb{E}\left(\frac{Z_1^i(j)}{M_0(i, j)} \log ^{+} \frac{Z_1^i(j)}{M_0(i, j)}\right)<\infty \quad \forall 1 \leq i, j \leq d.
\end{equation}

Our aim is to investigate the rate of quenched $L^\alpha$ convergence of the normalized population components defined in (\ref{EQ50}). In the single-type case, the normalized process is a martingale, making martingale based arguments particularly effective; see \cite{HL2014}. However, the normalizing factor in the multi-type setting is an entry of products of random mean matrices, so the resulting process is no longer a martingale. Grama, Liu and Pin \cite{GLP2023} introduced a so called fundamental martingale, which, under the quenched law, can be expressed as a weighted combination of the naturally normalized population components; see (\ref{10.1eq1}). A natural approach is therefore to apply the martingale based arguments developed for the single-type case to the fundamental martingale and then extend the resulting conclusions to the naturally normalized population components. This also raises an interesting question: do these two processes exhibit the same asymptotic behavior? This question provides the main motivation for our study. We now recall the definition of the fundamental martingale, which will also serve as the starting point for our analysis.

For $n, k \geq 0$, let $\rho_{n, n+k}$ be the spectral radius of $M_{n, n+k}=M_n \cdots M_{n+k}$. By the Perron--Frobenius theorem, $\rho_{n, n+k}$ is an eigenvalue of $M_{n, n+k}$. Let $U_{n, n+k}$ be a corresponding non-negative eigenvector, associated with $\rho_{n, n+k}$ and normalized by $\left\|U_{n, n+k}\right\|=1$. Lemma 3.3 and Theorem 1 of \cite{Hennion1997} show that the limit
\begin{equation}\label{eq25}
U_{n, \infty}:=\lim _{k \rightarrow \infty} U_{n, n+k}
\end{equation}
exists a.s., with $U_{n, \infty}>0$ and $\left\|U_{n, \infty}\right\|=1$. Moreover, the sequence ($U_{n, \infty}$) satisfies
\begin{equation}\label{eq24}
M_n U_{n+1, \infty}=\lambda_n U_{n, \infty},
\end{equation}
where $\lambda_n, n \geq 0$ are positive random scalars, called the pseudo-spectral radii of the random matrices $\left(M_n\right)$. Set $\lambda_{n, n+k}:=\lambda_n \cdots \lambda_{n+k}$ for $n,k\geq0$.  Iterating (\ref{eq24}) yields
\begin{equation}\label{eq26}
M_{n, n+k} U_{n+k+1, \infty}=\lambda_{n, n+k} U_{n, \infty}, \quad n, k \geq 0.
\end{equation}
For $1\leq i\leq d$, the sequence $\left(W_n^i\right)$ is defined by
\begin{equation}\label{eq10}
W_0^i=1\quad \text{and}\quad W_n^i=\frac{\left\langle Z_n^i, U_{n, \infty}\right\rangle}{\lambda_{0, n-1} U_{0, \infty}(i)}, \quad n \geq 1.
\end{equation}
For each $1\leq i\leq d$, Grama, Liu and Pin \cite{GLP2023} proved that $(W_n^i)$ is a non-negative martingale. Hence it converges $\mathbb{P}$-a.s. to a non-negative limit $W^i$, with $\mathbb{E}_{\xi} W^i \leq 1$ by Fatou's lemma. The limit $W^i$ coincides with that in (\ref{EQ50}). If $W^i$ is non-degenerate, then $W_n^i$ converges to $W^i$ in $L^1$ and $\mathbb{E}_{\xi}W^i=1$ a.s.

By (\ref{eq10}), we obtain the following relationship between the fundamental martingale and the normalized population components:
\begin{equation}\label{10.1eq1}
W_n^i=\sum_{r=1}^d\frac{Z_n^i(r)U_{n,\infty}(r)}{\lambda_{0, n-1} U_{0, \infty}(i)}
=\sum_{r=1}^d\frac{M_{0,n-1}(i,r)U_{n,\infty}(r)}{\lambda_{0, n-1} U_{0, \infty}(i)}\frac{Z_n^i(r)}{M_{0,n-1}(i,r)}.
\end{equation}
The coefficients are nonnegative and sum to one by \eqref{eq26}. Thus $W_n^i$ is a convex combination of the normalized components; this structure suggests that certain behaviors of $W_n^i$ may be transferable to $Z_n^i(r)/M_{0,n-1}(i,r).$ This relation facilitates moment comparisons. It also raises a distinct question about convergence rates: does exponential convergence of the martingale force every normalized component to converge at the same rate?

For $d=1$, the distinction disappears. In that case $U_{n,\infty}=1$ and $\lambda_{0,n-1}=m_0\cdots m_{n-1}$, where $m_n$ is the quenched offspring mean in generation $n$, and $W_n=Z_n/\mathbb{E}_\xi Z_n=Z_n/(m_0\cdots m_{n-1})$. Huang and Liu \cite{HL2014} established a criterion for quenched $L^\alpha$ convergence and studied its exponential rate. For \(d\ge2\), we first consider the fundamental martingale. We establish logarithmic moment conditions for quenched $L^\alpha$ boundedness of $(W_n^i)$ and for finiteness of the corresponding moments of its limit. Under condition $\mathbf{(A)}$, these conditions yield a quenched moment criterion. We then derive sufficient exponential rates and necessary restrictions on those rates. Under suitable moment conditions, we get the critical rate is $e^{\gamma/2}$. Finally, we prove exponential quenched $L^\alpha$ convergence of the normalized population components and show that their admissible rates can differ from those of the martingale. The separation is expressed through the exponential growth of second order minors of the mean matrix products.

The paper is organized as follows. Section~\ref{sec:results} presents the notation and main results. Section~\ref{sec:proof-moments} develops the auxiliary estimates and the double martingale structure, and proves the moment criterion. Sections~\ref{sec:proof-rates} and \ref{sec:proof-critical} establish the martingale convergence rates and their critical value. Sections~\ref{sec:proof-components} and \ref{sec:proof-separation} treat the normalized components and the separation of the two convergence rates, respectively.

\section{Notation and main results}\label{sec:results}
Let $\mathbb N=\{0,1,\ldots\}$ and write $\mathbf1_A$ for the indicator of an event $A$. For $x,y\in\mathbb R^d$, set
\[
\langle x,y\rangle=\sum_{j=1}^d x(j)y(j),
\qquad \|x\|=\sum_{j=1}^d|x(j)|.
\]
For $M\in\mathcal M_d(\mathbb R)$, the space of real $d\times d$ matrices, let $\|M\|=\sup_{\|x\|=1}\|Mx\|$ be the induced operator norm. A matrix or vector is denoted by $X>0$ when all of its entries are strictly positive. We use $a\wedge b=\min\{a,b\}$, $a\vee b=\max\{a,b\}$, $\log^+x=\log(x\vee1)$ and $\log^-x=-\log(x\wedge1)$, with $\log^+0=0$ and $\log^-0=+\infty$. Throughout the paper, the symbol $C$, possibly with subscripts, denotes a positive deterministic constant whose value may change from one occurrence to the next.

We now define the MBPRE precisely. Let $\xi=\left(\xi_n\right)_{n \geq 0}$ be the random environment, which is an i.i.d. sequence with values in an abstract space $\mathbb{X}$. To each realization of $\xi_n$, we associate $d$ probability generating functions: for $1 \leq r \leq d$,
$$
f_n^r(s)=\sum_{k_1, \cdots, k_d=0}^{\infty} p_{k_1, \cdots, k_d}^r\left(\xi_n\right) s_1^{k_1} \cdots s_d^{k_d}, \quad s=\left(s_1, \cdots, s_d\right) \in[0,1]^d.
$$
A $\operatorname{MBPRE}\left(Z_n\right)$ in the random environment $\xi$ is a process with values in $\mathbb{N}^d$ such that, for all $n \geq 0$,
\begin{align}\label{eq11}
Z_{n+1}=\sum_{r=1}^d \sum_{l=1}^{Z_n(r)} N_{l, n}^r,
\end{align}
where $Z_0 \in \mathbb{N}^d$ is fixed, $Z_n(j)$ represents the number of particles of type $j$ in generation $n$, and $N_{l, n}^r(j)$ denotes the number of offspring of type $j$ at time $n+1$ produced by the $l$-th particle of type $r$ in generation $n$. The random vectors $N_{l, n}^r= (N_{l, n}^r(1), \cdots, N_{l, n}^r(d))$, indexed by $l \geq 1, n \geq 0$ and $r \in\{1, \cdots, d\}$, are conditionally independent and have the same probability generating function $f_n^r$, given the environment $\xi$. Set $f_n:=\left(f_n^1, \cdots, f_n^d\right)$. When the process starts with one initial particle of type $i$, i.e. $Z_0=e_i$, we write $Z_n^i$ instead of $Z_n$.

Denote by $\mathbb{P}_{\xi}$ the conditional probability when the environment $\xi$ is given; it is called quenched law. Let $\tau$ be the law of the environment $\xi$. Then, the total probability $\mathbb{P}$, called annealed law, is defined by $\mathbb{P}(d x, d \xi)=\mathbb{P}_{\xi}(d x) \tau(d \xi)$. The expectation with respect to $\mathbb{P}_{\xi}$ and $\mathbb{P}$ are denoted respectively by $\mathbb{E}_{\xi}$ and $\mathbb{E}$. By our notation the quenched probability generating function of $N_{l, n}^r$ is
$$
f_n^r(s)=\mathbb{E}_{\xi}\left(\prod_{j=1}^d s_j^{N_{l, n}^r(j)}\right), \quad s=\left(s_1, \ldots, s_d\right) \in[0,1]^d.
$$
For $n \geq 0$, let $M_n$ be the $d \times d$ random matrix whose $(i, j)$-th entry $M_n(i, j)$ is the conditioned mean of the number of children of type $j$ produced by a particle of type $i$ at time $n$:
$$
M_n(i, j):=\frac{\partial f_n^i}{\partial s_j}(\mathbf{1})=\mathbb{E}_{\xi}\left[Z_{n+1}(j) \mid Z_n=e_i\right], \quad 1 \leq i, j \leq d, n \geq 0,
$$
where $\frac{\partial f_n^i}{\partial s_j}(\mathbf{1})$ is the left derivative at $\mathbf{1}=(1, \cdots, 1) \in \mathbb{R}^d$ of the $d$-dimensional probability generating function $f_n^i$ with respect to $s_j$. Since the sequence $(\xi_n)$ is i.i.d., the sequence of random matrices ($M_n$) is also i.i.d. We define the products of these matrices by
$$
M_{k, n}:=M_k \cdots M_n, \quad 0 \leq k \leq n .
$$
Notice that we have
$$
\mathbb{E}_{\xi} Z_{n+1}^i(j)=M_{0, n}(i, j), \quad n \geq 0, \quad 1 \leq i, j \leq d.
$$

Let $\mathcal{G}_{+}^0$ be the subset of the matrices of $\mathcal{M}_d(\mathbb{R})$ with strictly positive entries. According to the results Lemma 3.3 and Theorem 1 in Hennion \cite{Hennion1997}, if $M_0$ is allowable in the sense that every row and column contains a strictly positive element, and if the positivity condition
\begin{equation}\label{eq46}
\mathbb{P}\left(\bigcup_{n \geq 0}\left\{M_{0, n} \in \mathcal{G}_{+}^0\right\}\right)>0
\end{equation}
holds, then the random vectors $U_{n, \infty}$ and the random scalars $\lambda_n$ are well defined by (\ref{eq25}) and (\ref{eq24}), and satisfy (\ref{eq26}). Note that the sequences ($U_{n, \infty}$) and ($\lambda_n$) are stationary and ergodic. Now we introduce a classification of MBPRE's. Under the following moment condition
\begin{equation}\label{eq27}
\mathbb{E} \log ^{+}\left\|M_0\right\|<+\infty,
\end{equation}
by an argument of sub-additivity, the limit
$$
\gamma:=\lim _{n \rightarrow+\infty} \frac{1}{n} \mathbb{E} \log \left\|M_{0, n-1}\right\|=\inf _{n \geq 1} \frac{1}{n} \mathbb{E} \log \left\|M_{0, n-1}\right\|,
$$
exists; it is called Lyapunov exponent of the sequence $(M_n)_{n \geq 0}$. Moreover, Furstenberg and Kesten established in \cite{FK1960} a strong law of large numbers for $\log \left\|M_{0, n-1}\right\|$ :
$$
\lim _{n \rightarrow+\infty} \frac{1}{n} \log \left\|M_{0, n-1}\right\|=\gamma \quad \text{a.s. }
$$
We say that a MBPRE is supercritical if $\gamma>0$, critical if $\gamma=0$, and subcritical if $\gamma<0$. In this paper, the process $\left(Z_n\right)$ will always be supercritical, i.e. $\gamma>0.$

Our first theorem relates logarithmic offspring moment conditions to quenched $L^\alpha$ boundedness of the fundamental martingale and finiteness of the limit's $\alpha$-th moment. Under condition $\mathbf{(A)}$, these properties are equivalent and provide the moment control needed for the subsequent rate estimates.
\begin{thm}\label{Thm1}
Assume that (\ref{eq46}) and (\ref{eq27}) hold. Let $\alpha>1$. Consider the following assertions:
\begin{itemize}[leftmargin=4em,itemsep=0pt]
\item[(i)]  $\mathbb{E}\log\mathbb{E}_{\xi}\left(\frac{Z^i_1(j)}{M_0(i,j)}\right)^{\alpha}<\infty \ \ \forall1\leq i,j\leq d;$
\item[(ii)] $\mathbb{E}\log\mathbb{E}_{\xi}(W_{1}^i)^{\alpha}<\infty \ \ \forall1\leq i\leq d;$
\item[(iii)] $\sup_{n\geq0}\mathbb{E}_{\xi}(W_{n}^i)^{\alpha}<\infty \ \mathrm{a.s.} \ \ \forall1\leq i\leq d.$
\item[(iv)] $0<\mathbb{E}_{\xi}(W^i)^\alpha<\infty \ \mathrm{a.s.} \ \ \forall1\leq i\leq d.$
\end{itemize}


\noindent The following implications hold: $(i)\Rightarrow(ii)\Rightarrow(iii)\Rightarrow(iv).$ If additionally the Furstenberg-Kesten condition $\mathbf{(A)}$ holds, then $(i)\Leftrightarrow(ii)\Leftrightarrow(iii)\Leftrightarrow(iv).$
\end{thm}
Assertion $(iii)$ is equivalent to convergence of $W_n^i$ to $W^i$ in $L^\alpha(\mathbb P_\xi)$ for almost all environment. In particular, it implies $\mathbb E_\xi W^i=1$ a.s. When $d=1$, the theorem recovers the quenched moment criterion of Huang and Liu \cite{HL2014}.

For comparison, consider the annealed setting. Let $\alpha>1$ be such that $\mathbb{E}M_0(i,j)^{1-\alpha}<\infty$ for all $1\leq i,j\leq d$. Under the Furstenberg-Kesten condition $\mathbf{(A)}$, Grama, Liu and Pin \cite{GLP2022} proved that $$W_n^i \longrightarrow W^i \ \text{in} \ L^\alpha(\mathbb{P}) \ \ \forall 1\leq i\leq d$$ if and only if
$$
\mathbb{E}\left(\frac{Z_1^i(j)}{M_0(i, j)}\right)^\alpha<\infty \ \forall 1\leq i,j\leq d  \ \text { and }  \ \lim_{n\rightarrow\infty}(\mathbb{E}\|M_{0,n-1}\|^{1-\alpha})^{1/n}<1.
$$
In the annealed framework, the presence of an additional expectation requires integrating over the environment, which requires imposing further restrictions on the term $\mathbb{E}_{T^n\xi}(\lambda_{0,n-1}U_{0,\infty}(i))^{1-\alpha}$; hence condition $\lim_{n\rightarrow\infty}(\mathbb{E}\|M_{0,n-1}\|^{1-\alpha})^{1/n}<1$ is needed. In contrast, in the quenched setting, we use relation (\ref{eq26}) together with Lemma \ref{lem7} to ensure the a.s. convergence of the relevant series under $\mathbb{P}_{\xi},$ and hence the required moment conditions are $\mathbb{E}\log\lambda_0>0$ and $\mathbb{E}\log\mathbb{E}_{\xi}(\frac{Z^i_1(j)}{M_0(i,j)})^{\alpha}<\infty \ \forall1\leq i,j\leq d.$ 

The next theorem gives sufficient conditions for exponential convergence in quenched $L^\alpha$ and necessary restrictions on the admissible exponential rates.

\begin{thm}\label{thm3}
 Let $\alpha>1$ and $\rho > 1$.

(i) Assume that $\mathbf{(A)}$ and (\ref{eq27}) hold. Let $1<\alpha\leq2.$ Suppose that, for some $\beta \in[\alpha, 2]$,
$$
\mathbb{E} \log \mathbb{E}_{\xi}(W_1^i)^\beta<\infty \quad \forall 1\leq i\leq d, \quad \text { and } \quad \rho<\exp\left\{\left(1-\frac{1}{\beta}\right)\gamma\right\}.
$$
Then, for all $1\leq i\leq d,$
\begin{align}\label{EQ1}
\lim_{n\rightarrow\infty}\rho^n\left(\mathbb{E}_{\xi}|W^i-W_n^i|^\alpha\right)^{1/\alpha}=0 \quad \mathrm{a.s.}
\end{align}
Conversely, suppose that $\mathbb{E}|\log\mathbb{E}_{\xi}|W_{1}^i-1|^\alpha|<\infty \ \ \forall1\leq i\leq d,$ and that $(\ref{EQ1})$ holds. Then $\rho\leq\exp\{\gamma/2\}.$

(ii) Assume that (\ref{eq46}) and (\ref{eq27}) hold. Let $\alpha>2$. Suppose that
$$
\mathbb{E}\log\mathbb{E}_{\xi}(W^i_1)^\alpha<\infty \quad \forall 1\leq i\leq d, \quad \text {and} \quad \rho<\exp\left\{\frac{1}{2}\gamma\right\}.
$$
Then (\ref{EQ1}) holds. Conversely, assume in addition that condition $\mathbf{(A)}$ holds. Suppose that, for some $\beta\in[2,\alpha]$, $\mathbb{E}|\log\mathbb{E}_{\xi}|W_{1}^i-1|^\beta|<\infty \ \ \forall1\leq i\leq d$, and that $(\ref{EQ1})$ holds. Then $\rho\leq\exp\{(1-1/\beta)\gamma\}.$
\end{thm}

We mention that different conditions, namely condition $\mathbf{(A)}$ and condition (\ref{eq46}), are used in parts $(i)$ and $(ii),$ respectively. This is because the estimates of $\mathbb{E}_{\xi}|W_{n+1}^i-W_{n}^i|^\alpha$ differs slightly for the cases $1<\alpha<2$ and $\alpha>2$. More precisely, in the proof of Lemma \ref{lem10}, when $1<\alpha<2$, the function $x^{\alpha/2}$ is not convex, which leads to the right-hand side of inequality (\ref{EQ7}) to depend on the entries of the random matrix product $M_{0,n-1}(i,r)$. To establish the convergence of the series in (\ref{EQ7}), we therefore apply Lemma \ref{lem5}$(ii)$. In contrast, when $\alpha\geq2$, we exploit the convexity of $x^{\alpha/2}$ to carry out a more refined analysis, leading to estimates that depend on $\lambda_{0,n-1}U_{0,n-1}(i)$. Consequently, we are able to apply Lemma \ref{lem5}$(i)$ to prove the convergence of the series in (\ref{eq33}).

The following result reveals that the quenched $L^\alpha$ exponential convergence rate of $W_n^i$ has a critical value.

\begin{thm}\label{thm4}
Let $\alpha>1$. Assume that $\mathbf{(A)}$ and (\ref{eq27}) hold. Suppose that, for all $1\leq i\leq d,$
\begin{align}\label{EQ21}
\mathbb{E} \log ^{-} \mathbb{E}_{\xi}\left|W_{1}^i-1\right|^{\alpha \wedge 2}<\infty
\end{align}
and
\begin{align}\label{EQ22}
\mathbb{E} \log ^{+} \mathbb{E}_{\xi}\left|W_{1}^i-1\right|^{\alpha \vee 2}<\infty.
\end{align}
Then, for all $1\leq i\leq d$ and $1<\rho<e^{\gamma / 2},$ we have \eqref{EQ1} holds.

Conversely, if $\rho>e^{\gamma / 2}$, then, for all $1\leq i\leq d,$
\begin{align}\label{12.2eq1}
\limsup _{n \rightarrow \infty} \rho^n\left(\mathbb{E}_{\xi}\left|W^i-W_n^i\right|^\alpha\right)^{1 / \alpha}>0 \quad \mathrm{a.s.}
\end{align}
\end{thm}
Condition (\ref{EQ22}) provides the moment estimates needed to establish exponential convergence in quenched \(L^\alpha\) for every \(1<\rho<e^{\gamma/2}\). In contrast, condition (\ref{EQ21}) controls the negative logarithmic moments of the centered offspring fluctuations. Together with (\ref{EQ22}), it ensures the logarithmic integrability required for the converse estimates in Theorem \ref{thm3}, which, combined with the zero-one law, establishes the sharpness of the critical rate \(e^{\gamma/2}\). The next theorem combines martingale tail estimates with contraction of the mean matrix products to establish exponential quenched $L^\alpha$ convergence of every component to the same limit.
\begin{thm}\label{thm5}
Let $\alpha>1$ and $\rho > 1$. Assume that $\mathbf{(A)}$ and (\ref{eq27}) hold. Suppose that
$$
\mathbb{E}\log\mathbb{E}_{\xi}(W^i_1)^{\alpha\vee2}<\infty \quad \forall 1\leq i\leq d, \quad \text {and} \quad \rho<\exp\left\{\frac{1}{2}\gamma\right\}.
$$
Then there exists a constant $\rho_{1}\in(1,\rho)$ such that for all $1\leq i,j\leq d,$
\begin{align}\label{EQ31}
\lim_{n\rightarrow\infty}\rho_1^n\left(\mathbb{E}_{\xi}\left|\frac{Z_n^i(j)}{M_{0,n-1}(i, j)}-W^i\right|^\alpha\right)^{1/\alpha}=0 \quad \mathrm{a.s.}
\end{align}
\end{thm}
Theorem \ref{thm5} guarantees an exponential rate for the normalized components, but it does not show that their rate matches that of the fundamental martingale. The final theorem gives a condition, expressed through second-order minors of the mean matrix products, under which the martingale converges at rates that are incompatible with simultaneous convergence of all normalized components.
\begin{thm}\label{thm6}
Let \(\alpha>1\). Assume that $\mathbf{(A)}$ and (\ref{eq27}) hold, and that, for all \(1\le r\le d\), (\ref{EQ21}) and (\ref{EQ22}) hold. Let \(\rho>1\) satisfy
\begin{align}\label{10.7eq9}
2\gamma&-\lim_{n\to\infty}\frac1n
\log\max_{1\le r,s,j,t\le d}\left|M_{0,n-1}(r,j)M_{0,n-1}(s,t)
-M_{0,n-1}(r,t)M_{0,n-1}(s,j)\right|\nonumber\\
&\hspace{5cm}<\log\rho<\frac{\gamma}{2}.
\end{align}
The limit in (\ref{10.7eq9}) exists a.s. and is deterministic, with the convention \(\log0=-\infty\).
Then, for all \(1\le i\le d\),
\[
\lim_{n\to\infty}
\rho^n
\left(\mathbb E_\xi|W_n^i-W^i|^\alpha\right)^{1/\alpha}
=0
\qquad\mathrm{a.s.},
\]
whereas
\begin{align}\label{10.7eq10}
\limsup_{n\to\infty}
\rho^n
\max_{1\le i,j\le d}
\left(
\mathbb E_\xi
\left|
\frac{Z_n^i(j)}{M_{0,n-1}(i,j)}-W^i
\right|^\alpha
\right)^{1/\alpha}
>0 \ \mathrm{a.s.}
\end{align}
In particular, for each \(\rho\) satisfying (\ref{10.7eq9}), there exist deterministic indices \(i,j\) such that
\begin{align}\label{10.7eq11}
\mathbb P\left(
\limsup_{n\to\infty}
\rho^n
\left(
\mathbb E_\xi
\left|
\frac{Z_n^i(j)}{M_{0,n-1}(i,j)}-W^i
\right|^\alpha
\right)^{1/\alpha}
>0
\right)>0.
\end{align}
\end{thm}
\section{Proof of Theorem \ref{Thm1}}\label{sec:proof-moments}
We begin with the proof of Theorem \ref{Thm1}. Our approach is inspired by the method developed for the single-type case in \cite{HL2014}, but its extension to the multi-type setting presents additional challenges. A key ingredient is the double martingale structure associated with the fundamental martingale. Although this structure is well understood in the single-type case (see, e.g., \cite{BD1974,AR2004,LL2013,HL2014,WLLL2019}), its multi-type counterpart is more involved. Indeed, in the single-type case, martingale increments can be expressed as sums of centered offspring variables with a common normalization. In contrast, in the multi-type setting, these increments involve contributions from different types, weighted by the random vectors \(U_{n,\infty}\). We establish this  double martingale structure in Subsection 3.1, which allows us to apply martingale inequalities to derive upper bounds for the moments of \(W_{n+1}-W_n\).

The lower bounds require a different approach, as the method used in the single-type case does not extend directly to the multi-type setting. To overcome this difficulty, we exploit the conditional independence of offspring variables across types and apply conditional Jensen's inequality to isolate the contribution of a fixed type. Combining this argument with Burkholder's inequality, we obtain the required lower bounds for the centered offspring moments. Finally, to obtain the desired logarithmic moment conditions, we establish a convergence theorem in random environments driven by products of random matrices, which may be of independent interest. In Subsection 3.2, we give several lemmas that will be used repeatedly throughout the analysis.

\subsection{Double martingale structure}
In this subsection, we introduce the double martingale structure associated with \(W_n^i\), which will be used repeatedly in the proofs of our main results. Let
$$\mathcal{F}_0=\sigma(\xi), \  \mathcal{F}_n=\sigma\left(\xi, N_{l, k}^r(j), 0 \leq k \leq n-1,1 \leq r, j \leq d, l \geq 1\right) \  \text { for } n \geq 1.$$
Fix $n\geq0$ and let
\begin{align}\label{neq1}
D_{n,0}^i=0, \ \ D_{n,k}^i=\sum_{r=1}^d \frac{U_{n, \infty}(r)}{\lambda_{0, n-1} U_{0, \infty}(i)} \sum_{l=1}^{k}\left(W_{l, n}^r-1\right)\mathbf{1}_{\{Z_n^i(r)\geq l\}},
\end{align}
where
$$
W_{l, n}^r:=\frac{\langle N_{l, n}^r, U_{n+1, \infty}\rangle}{\lambda_n U_{n, \infty}(r)}.
$$
Let $\mathcal{G}_{n,0}=\mathcal{F}_n, \ \mathcal{G}_{n,k}=\sigma\{\mathcal{F}_n, W_{l,n}^r: 1\leq l\leq k,1\leq r\leq d\}.$ It is not difficult to verify that the sequence $(D_{n,k}^i)_{k\geq0}$ forms a martingale under $\mathbb{P}_{\xi}$ with respect to the filtration $(\mathcal{G}_{n,k})_{k\geq0}$ . In fact, as $W_{k, n}^r$ is independent of $\mathcal{G}_{n,k-1}$ under $\mathbb{P}_\xi$, thus, for all $k\geq1$ and $1 \leq i \leq d,$
\begin{align*}
\mathbb{E}_{\xi}\left(W_{k, n}^r|\mathcal{G}_{n,k-1}\right)
=\sum_{j=1}^d\frac{M_n(r,j)U_{n+1,\infty}(j)}{\lambda_n U_{n, \infty}(r)}=1,
\end{align*}
then \begin{align*}
\mathbb{E}_{\xi}(D_{n,k}^i|\mathcal{G}_{n,k-1})
&=D_{n,k-1}^i+\sum_{r=1}^d\frac{U_{n, \infty}(r)}{\lambda_{0, n-1} U_{0, \infty}(i)}\mathbf{1}_{\{Z_n^i(r)\geq k\}}\mathbb{E}_{\xi}\left(\left(W_{k, n}^r-1\right)|\mathcal{G}_{n,k-1}\right)\\
&=D_{n,k-1}^i.
\end{align*}
By (\ref{eq10}) and (\ref{eq11}), we get, for all $n\geq0$ and $1\leq i\leq d,$
\begin{align}\label{eq1}
W_{n+1}^i-W_n^i & =\sum_{j=1}^d \frac{U_{n+1, \infty}(j)}{\lambda_{0, n} U_{0, \infty}(i)} \sum_{r=1}^d \sum_{l=1}^{Z_n^i(r)} N_{l, n}^r(j)-W_n^i \nonumber\\
& =\sum_{r=1}^d \frac{U_{n, \infty}(r)}{\lambda_{0, n-1} U_{0, \infty}(i)} \sum_{l=1}^{Z_n^i(r)} \sum_{j=1}^d \frac{U_{n+1, \infty}(j) N_{l, n}^r(j)}{\lambda_n U_{n, \infty}(r)}-W_n^i \nonumber\\
& =\sum_{r=1}^d \frac{U_{n, \infty}(r)}{\lambda_{0, n-1} U_{0, \infty}(i)} \sum_{l=1}^{Z_n^i(r)}\left(W_{l, n}^r-1\right),
\end{align}
Then, we have
\begin{align*}
W_{n+1}^i-W_n^i
&=\sum_{r=1}^d \frac{U_{n, \infty}(r)}{\lambda_{0, n-1} U_{0, \infty}(i)} \sum_{l=1}^{\infty}\left(W_{l, n}^r-1\right)\mathbf{1}_{\{Z_n^i(r)\geq l\}}
=\lim_{k\rightarrow\infty}D_{n,k}^i.
\end{align*}
Therefore, $(W^i_{n+1} - W^i_n)_{n\geq0}$ is a martingale difference sequence under $\mathbb{P}_{\xi}$ with respect to the filtration $(\mathcal{F}_n)_{n\geq0}$, and can be regarded as the limit of the martingale $(D^i_{n,k}, \mathcal{G}_{n,k})_{k\geq0}$; that is why we refer to it as the double martingale structure. Our proofs of the theorems rely mainly on this double martingale structure, and we will apply classical convex inequalities to the martingale difference sequences $(D^i_{n,k} - D^i_{n,k-1})$ and $(W^i_{n+1} - W^i_n)$.

\subsection{Auxiliary results}\label{sub1}

We first recall the following Burkholder's inequality for martingales from \cite{CT2012}.

\begin{lem} (Burkholder's inequality, see e.g. \cite{CT2012}).
Let $\{f_n\}$ be a $L^1$ martingale with $f_0=0$. Let $Q_n=(\sum_{k=1}^n(f_k-f_{k-1})^2)^{1 / 2}$ and $Q=(\sum_{n=1}^{\infty}(f_n-f_{n-1})^2)^{1 / 2}$. Then for all $p>1,$
$$
\begin{gathered}
c_p\left\|Q_n\right\|_p \leq\left\|f_n\right\|_p \leq C_p\left\|Q_n\right\|_p, \\
c_p\|Q\|_p \leq \sup _n\left\|f_n\right\|_p \leq C_p\|Q\|_p,
\end{gathered}
$$
where $c_p=(p-1) / 18 p^{3 / 2}, C_p=18 p^{3 / 2} /(p-1)^{1 / 2}$.
\end{lem}
The second lemma is a direct consequence of the Marcinkiewicz-Zygmund inequality.
\begin{lem}\label{lem4}(\cite{Liu2001}, Lemma 1.4).
Let $(X_k)_{k\geq 1}$ be a sequence of i.i.d. random centered variables. Then we have for $\alpha>1,$
$$
\mathbb{E}\left|\sum_{k=1}^n X_k\right|^\alpha \leq\left\{\begin{array}{l}
\left(B_\alpha\right)^\alpha \mathbb{E}\left|X_k\right|^\alpha n, \quad \text { if } 1<\alpha \leq 2, \\
\left(B_\alpha\right)^\alpha \mathbb{E}\left|X_k\right|^\alpha n^{\frac{\alpha}{2}}, \quad \text { if } \alpha>2,
\end{array}\right.
$$
where $B_\alpha=2 \min \left\{k^{1 / 2}: k \in \mathbb{N}, k \geq \frac{\alpha}{2}\right\}$ is a constant depending only on $\alpha.$
\end{lem}

The third lemma gives some properties on the products of random matrices $M_{n,n+k}.$
\begin{lem}\label{lem12}
(\cite{GLM2023}, Lemma 7.1). Assume condition $\mathbf{(A)}$ holds. Then:

(i) for all $n, k \geq 0$ and $1 \leq i, j, r \leq d, \mathbb{P}$-$\mathrm{a.s.},$
\begin{align}\label{EQ32}
\frac{1}{D} \leq \frac{M_{n, n+k}(i, j)}{M_{n, n+k}(i, r)} \leq D \quad \text { and } \quad \frac{1}{D} \leq \frac{M_{n, n+k}(i, j)}{M_{n, n+k}(r, j)} \leq D ;
\end{align}

(ii) for all $n \geq 0$ and $1 \leq i \leq d, \mathbb{P}$-$\mathrm{a.s.},$
\begin{align}\label{EQ34}
\frac{1}{d D} \leq U_{n, \infty}(i) \leq 1 ;
\end{align}

(iii) for all $n, k \geq 0$ and $1 \leq i, j \leq d, \mathbb{P}$-$\mathrm{a.s.},$
\begin{align}\label{EQ35}
\frac{1}{d D^2} \leq \frac{M_{n, n+k}(i, j) U_{n+k+1, \infty}(j)}{\lambda_{n, n+k} U_{n, \infty}(i)} \leq 1 .
\end{align}
\end{lem}

The following lemma provides two alternative expressions for $\gamma$. The first part is the strong law of large numbers for the product sequence $\lambda_{0, n-1}$. The second part is the strong law of large numbers for the entries $M_{0,n-1}(i,j)$ of the random matrix product.

\begin{lem}\label{lem5}
(i) (\cite{GLP2023}, Proposition 2.5). Assume that the conditions (\ref{eq46}) and (\ref{eq27}) hold. Then
\[
\lim _{n \rightarrow+\infty} \frac{1}{n} \log \lambda_{0, n-1}=\mathbb{E}\log\lambda_0=\gamma \quad \text {a.s.}
\]

(ii) (\cite{FK1960}, Corollary). Assume that the conditions $\mathbf{(A)}$ and (\ref{eq27}) hold. Then for all $1\leq i,j\leq d,$
$$
\lim _{n \rightarrow+\infty} \frac{1}{n} \log M_{0, n-1}(i, j)=\gamma \quad \text {a.s.}
$$
\end{lem}
We further establish a convergence result for random environments driven by these products of random matrices.


\begin{lem}\label{lem7}
Let $(\eta_n)_{n\geq0}$ be a stationary and ergodic sequence of non-negative random variables, and assume that $\mathbb{E} \log ^{+} \eta_0<\infty.$

(i) If conditions (\ref{eq46}) and (\ref{eq27}) hold, then, for all $s<0$, $1 \leq i\leq d,$
\begin{align}\label{eq29}
\sum_{n=0}^{\infty}(\lambda_{0,n-1}U_{0,\infty}(i))^{s}\eta_n<\infty \quad  \mathrm{a.s.}
\end{align}
Conversely, if $(\eta_n)_{n\geq0}$ is additionally assumed to be i.i.d., then (\ref{eq29}) implies that
$\mathbb{E} \log ^{+} \eta_0<\infty.$

(ii) If conditions $\mathbf{(A)}$ and (\ref{eq27})  hold, then, for all $s<0$, $1 \leq i, j \leq d,$
\begin{align}\label{EQ29}
\sum_{n=0}^{\infty}\left(M_{0, n-1}(i, j)\right)^s \eta_n<\infty \quad  \mathrm{a.s.}
\end{align}
Conversely, if $(\eta_n)_{n\geq0}$ is additionally assumed to be i.i.d., then (\ref{EQ29}) implies that
$\mathbb{E} \log ^{+} \eta_0<\infty.$
\end{lem}
\begin{proof}
We first prove part $(i).$ It suffices to show that
$$
\sum_{n=0}^{\infty}\left(\lambda_{0,n-1}U_{0,\infty}(i)\right)^{s}\max(\eta_n,1)<\infty \quad \text {a.s.}
$$
Since \(U_{0,\infty}(i)\) is strictly positive and finite a.s., Lemma \ref{lem5} $(i)$ and supercriticality imply that
\begin{equation*}
\lim_{n\to\infty} \frac{1}{n}\log\left(\lambda_{0,n-1}U_{0,\infty}(i)\right) = \gamma>0 \qquad \text{a.s.}
\end{equation*}
On the other hand, $(\eta_n)_{n\geq0}$ is stationary and ergodic, by the ergodic theorem, the assumption $\mathbb{E}\log^+\eta_0 < \infty$ yields
\begin{equation*}
\frac{1}{n}\sum_{k=0}^{n-1}\log^+\eta_k \longrightarrow \mathbb{E}\log^+\eta_0 \qquad \text{a.s.}
\end{equation*}
Consequently,
\begin{equation*}
\frac{\log^+\eta_n}{n} = \frac{n+1}{n}\left(\frac{1}{n+1}\sum_{k=0}^{n}\log^+\eta_k\right) - \frac{1}{n}\sum_{k=0}^{n-1}\log^+\eta_k \longrightarrow 0 \qquad \text{a.s.}
\end{equation*}
Combining these limits, we obtain
\begin{align*}
\lim_{n\to\infty}\frac{1}{n}&\log\left[\left(\lambda_{0,n-1}U_{0,\infty}(i)\right)^s \max\{\eta_n,1\}\right]\\
&= s\lim_{n\to\infty}\frac{1}{n}\log\left(\lambda_{0,n-1}U_{0,\infty}(i)\right) + \lim_{n\to\infty}\frac{\log^+\eta_n}{n} \notag
= s\gamma < 0 \qquad \text{a.s.}
\end{align*}
Thus,
\begin{equation*}
\limsup_{n\to\infty}\left[\left(\lambda_{0,n-1}U_{0,\infty}(i)\right)^s\max\{\eta_n,1\}\right]^{1/n} = e^{s\gamma} < 1 \qquad \text{a.s.}
\end{equation*}
By Cauchy's root test, (\ref{eq29}) follows.

For the converse, suppose that \((\eta_n)_{n\ge0}\) is i.i.d. and that the series in (\ref{eq29}) converges a.s. Assume, towards a contradiction, that \(\mathbb E\log^+\eta_0=\infty\). For every \(b>0\), the tail integral formula gives
\begin{align*}
\mathbb{E} \log ^{+} \eta_0&=\int_0^{\infty} \mathbb{P}\left(\log ^{+} \eta_0>t\right) d t\\
&\leq b+\sum_{n=1}^{\infty} \int_{b n}^{b(n+1)} \mathbb{P}\left(\log ^{+} \eta_0>bn\right) d t\\
&= b+b\sum_{n=1}^{\infty}\mathbb{P}\left(\log ^{+} \eta_0>bn\right).
\end{align*}
Thus, by identical distribution,
$$
\sum_{n=1}^{\infty} \mathbb{P}\left(\log ^{+} \eta_n>b n\right)=\infty.
$$
Independence and the second Borel-Cantelli lemma then imply that
\begin{align}\label{EQ8}
\mathbb{P}\left(\log ^{+} \eta_n>b n  \ \ \text{infinitely often} \right)=1.
\end{align}
Choose $b>-s\gamma$ and then $\varepsilon>0$ sufficiently small that $b+s(\gamma+\varepsilon)>0.$ By Lemma \ref{lem5} $(i),$ for all sufficiently large $n$,
$$
\frac{1}{n} \log \left(\lambda_{0, n-1} U_{0, \infty}(i)\right) \leq \gamma+\varepsilon.
$$
Since $s<0$, it follows that  $$s \log \left(\lambda_{0, n-1} U_{0, \infty}(i)\right) \geq s(\gamma+\varepsilon) n .$$
By (\ref{EQ8}), there are infinitely many \(n\) for which \(\log^+\eta_n>bn\). For each such \(n\), we have \(\eta_n>1\), and hence \(\log\eta_n=\log^+\eta_n>bn\). Therefore, for infinitely many sufficiently large \(n\),
\begin{align}\label{EQ10}
\log \left[\left(\lambda_{0, n-1} U_{0, \infty}(i)\right)^s \eta_n\right] & =s \log \left(\lambda_{0, n-1} U_{0, \infty}(i)\right)+\log \eta_n \nonumber\\
& >[s(\gamma+\varepsilon)+b]n .
\end{align}
The coefficient on the right-hand side is strictly positive. Thus the summands in (\ref{eq29}) fail to converge to zero a.s., contradicting the assumed convergence of the series. We conclude that
\[
\mathbb E\log^+\eta_0<\infty.
\]
Part $(ii)$ follows by the same argument, using Lemma \ref{lem5}$(ii)$ in place of Lemma \ref{lem5}$(i).$ This completes the proof.
\end{proof}

\subsection{Proof of Theorem \ref{Thm1}}
We establish the implications in four steps.

\textbf{Step1.} We first prove $(i)\Rightarrow(ii).$ By the convexity of $x\mapsto x^{\alpha}$ and the fact that $\sum_{j=1}^d\frac{M_{0}(i,j)U_{1,\infty}(j)}{\lambda_0U_{0,\infty}(i)}=1$, for all $1\leq i\leq d,$
\begin{align*}
\mathbb{E}\log\mathbb{E}_{\xi}(W_{1}^i)^{\alpha}
&\leq\mathbb{E}\log\mathbb{E}_{\xi}\sum_{j=1}^d\frac{M_{0}(i,j)U_{1,\infty}(j)}{\lambda_0U_{0,\infty}(i)}\left(\frac{Z_1^i(j)}{M_0(i,j)}\right)^\alpha
\\
&\leq\sum_{j=1}^d\mathbb{E}\log\mathbb{E}_{\xi}\left(\frac{Z_1^i(j)}{M_0(i,j)}\right)^{\alpha}<\infty.
\end{align*}

Conversely, suppose that condition $\mathbf{(A)}$ holds. By (\ref{EQ35}), for all $n \geq 0$ and $1 \leq i, r \leq d,$
\begin{align}\label{9.26eq2}
\frac{1}{d D^2} \leq \frac{M_{0, n-1}(i, j) U_{n, \infty}(j)}{\lambda_{0, n-1} U_{0, \infty}(i)} \leq 1.
\end{align}
Therefore, for all $n \geq 0$ and $1 \leq i, j \leq d,$
\begin{align}\label{9.26eq1}
\frac{Z_n^i(j)}{M_{0, n-1}(i, j)} & \leq d D^2 \frac{M_{0, n-1}(i, j) U_{n, \infty}(j)}{\lambda_{0, n-1} U_{0, \infty}(i)} \frac{Z_n^i(j)}{M_{0, n-1}(i, j)} \leq d D^2 W_n^i.
\end{align}
Taking $n=1$, we have
\begin{align*}
\mathbb{E}\log\mathbb{E}_{\xi}\left(\frac{Z_1^i(j)}{M_0(i,j)}\right)^{\alpha}\leq\mathbb{E}\log(dD^2)^\alpha
+\mathbb{E}\log\mathbb{E}_{\xi}(W_1^i)^\alpha<\infty.
\end{align*}
This completes the proof of $(ii)\Rightarrow(i).$

$\mathbf{Step2.}$ We next prove that $(ii)\Rightarrow(iii).$ We consider the cases \(1<\alpha\leq2\) and \(\alpha>2\) separately. For the case $\alpha\in(1, 2].$ Applying Burkholder's inequality to the martingale difference sequence $(W_{n+1}^i-W_{n}^i)$ and the subadditivity of the function $x\rightarrow x^{\alpha/2}$, we have, for all $1\leq i\leq d,$
\begin{align*}
\sup_{n\geq0}\mathbb{E}_{\xi}|W^i_n-1|^\alpha&
\leq C\mathbb{E}_{\xi}\left(\sum_{n=0}^{\infty}|W^i_{n+1}-W^i_{n}|^2\right)^{\alpha/2}
\leq C\sum_{n=0}^{\infty}\mathbb{E}_{\xi}|W^i_{n+1}-W^i_{n}|^\alpha \ \ \mathrm{a.s.}
\end{align*}
We therefore estimate the moments of the martingale increments. Conditional on \(\xi\), the random variables \((W_{l,n}^r-1)_{l\geq1}\) are i.i.d., centered, and independent of \(Z_n^i\). By Lemma \ref{lem4},
\begin{align*}
\mathbb{E}_{\xi}\left(\left|\sum_{l=1}^{Z_n^i(r)}\left(W_{l, n}^r-1\right)\right|^{\alpha}|\mathcal{F}_n\right)
&\leq B_{\alpha}^{\alpha}Z_{n}^{i}(r)\mathbb{E}_{\xi}\left|W_{1, n}^r-1\right|^{\alpha}.
\end{align*}
Combining this estimate with the decomposition (\ref{eq1}) and applying the convexity of $x\mapsto x^{\alpha}$ ($\sum_{j=1}^{d}U_{n,\infty}(j)=1$), we obtain
\begin{align}\label{eq2}
\mathbb{E}_{\xi}\left(\left|W_{n+1}^i-W_n^i\right|^{\alpha}|\mathcal{F}_n\right)
&\leq\sum_{r=1}^d \frac{U_{n, \infty}(r)}{\left(\lambda_{0, n-1} U_{0, \infty}(i)\right)^{\alpha}}\mathbb{E}_{\xi}\left(\left|\sum_{l=1}^{Z_n^i(r)}\left(W_{l, n}^r-1\right)\right|^{\alpha}|\mathcal{F}_n\right)\nonumber\\
&\leq B_{\alpha}^{\alpha}\frac{W_{n}^i}{\left(\lambda_{0, n-1} U_{0, \infty}(i)\right)^{\alpha-1}}\max_{1\leq j\leq d}\mathbb{E}_{\xi}\left|W_{1, n}^j-1\right|^{\alpha}.
\end{align}
Taking conditional expectations and using \(\mathbb E_\xi W_n^i=1\), we deduce that
\begin{align*}
\mathbb{E}_{\xi}\left|W_{n+1}^i-W_n^i\right|^{\alpha}
\leq \frac{B_{\alpha}^{\alpha}}{\lambda_{0, n-1} U_{0, \infty}(i)^{\alpha-1}}\max_{1\leq j\leq d}\mathbb{E}_{\xi}|W_{1, n}^j-1|^{\alpha}.
\end{align*}
Consequently,
\begin{align*}
\sup_{n\geq0}\mathbb{E}_{\xi}|W^i_n-1|^\alpha
&\leq B_{\alpha}^{\alpha}\sum_{n=0}^\infty(\lambda_{0, n-1} U_{0, \infty}(i))^{1-\alpha}\max_{1\leq j\leq d}\mathbb{E}_{\xi}|W_{1, n}^j-1|^{\alpha}\\
&\leq B_{\alpha}^{\alpha}\sum_{j=1}^d\sum_{n=0}^\infty(\lambda_{0, n-1} U_{0, \infty}(i))^{1-\alpha}\mathbb{E}_{\xi}|W_{1, n}^j-1|^{\alpha} \ \ \mathrm{a.s.}
\end{align*}
It remains to establish the a.s. convergence of the series on the right-hand side. Since \(\mathbb E_\xi W_{1,n}^r=1\), Jensen's inequality gives \(\mathbb E_\xi(W_{1,n}^r)^\alpha\geq1\). Using
\begin{align}\label{9.25eq1}
(x_1+\cdots+x_n)^\alpha\leq n^{\alpha-1}(x_1^\alpha+\cdots+x_n^\alpha), \ \ x_1,\cdots, x_n\geq0, \alpha>1,
\end{align}
we have
$
\mathbb{E}_{\xi}|W_{1,n}^{j}-1|^{\alpha}\leq 2^{\alpha-1}[\mathbb{E}_{\xi}(W_{1,n}^{j})^{\alpha}+1]\leq2^\alpha\mathbb{E}_{\xi}(W_{1,n}^{j})^{\alpha}.
$
By the stationarity of the environment and assumption $(ii),$ we have, for all $\alpha>1$ and $1\leq j\leq d$;
\begin{align}\label{9.25eq2}
\mathbb{E}\log^{+}\mathbb{E}_{\xi}|W_{1,n}^{j}-1|^{\alpha}
\leq\alpha\log2+\mathbb{E}\log\mathbb{E}_{\xi}(W_{1}^j)^{\alpha}
<\infty.
\end{align}
Thus, Lemma \ref{lem7}$(i)$, applied with \(s=1-\alpha<0\), yields
\[\sum_{n=0}^{\infty}(\lambda_{0,n-1}U_{0,\infty}(i))^{1-\alpha}\mathbb E_\xi|W_{1,n}^j-1|^\alpha<\infty \ \ \text{a.s.}\]
for all \(1\leq i,j\leq d\). It follows that
$\sup_{n\geq0}\mathbb E_\xi|W_n^i-1|^\alpha<\infty \ \text{a.s.}$
We obtain $\sup_{n\geq0}\mathbb{E}_{\xi}(W_{n}^i)^{\alpha}<\infty$ a.s. for all $1\leq i\leq d$. This proves $(iii)$ for \(1<\alpha\leq2\).

We now turn to the case $\alpha>2$. In this case, we use the double martingale structure introduced in Section 3.1. Using the convexity of $x\mapsto x^2$ (\(\sum_{r=1}^{d}U_{n,\infty}(r)=1\)),
\begin{align*}
\sum_{k=1}^{\infty}\left|D_{n,k}^i-D_{n,k-1}^i\right|^2
&\leq \sum_{r=1}^d\frac{U_{n,\infty}(r)}{(\lambda_{0, n-1} U_{0, \infty}(i))^2}\sum_{l=1}^{Z_n^i(r)}\left|W_{l,n}^r-1\right|^2\nonumber\\
&\leq W_n^i\max_{1\leq j\leq d}\sum_{l=1}^{Z_n^i(j)}\frac{1}{Z_n^i(j)}\frac{|W_{l,n}^j-1|^2}{\lambda_{0, n-1} U_{0, \infty}(i)}.
\end{align*}
Applying Burkholder's inequality to the martingale difference sequence $(D_{n,k}^i-D_{n,k-1}^i)$ and the convexity of $x\mapsto x^{\alpha/2},$ we get
\begin{align}\label{eq30}
\mathbb{E}_{\xi}\left|W_{n+1}^i-W_n^i\right|^{\alpha}
&\leq\mathbb{E}_{\xi}\sup_{k}\left|D_{n,k}^i\right|^{\alpha}\leq B\mathbb{E}_{\xi}\left(\sum_{k=1}^{\infty}\left|D_{n,k}^i-D_{n,k-1}^i\right|^2\right)^{\alpha/2}\nonumber\\
&\leq B\mathbb{E}_{\xi}\left(\sum_{r=1}^d\sum_{l=1}^{Z_n^i(r)}
\frac{1}{Z_n^i(r)}W_n^i\frac{|W_{l,n}^r-1|^2}{\lambda_{0, n-1} U_{0, \infty}(i)}\right)^{\alpha/2}\nonumber\\
&\leq Bd^{\alpha/2-1}\sum_{r=1}^d\mathbb{E}_{\xi}\left(\sum_{l=1}^{Z_n^i(r)}
\frac{1}{Z_n^i(r)}W_n^i\frac{|W_{l,n}^r-1|^2}{\lambda_{0, n-1} U_{0, \infty}(i)}\right)^{\alpha/2}\nonumber\\
&\leq B\sum_{r=1}^d\mathbb{E}_{\xi}\left[\sum_{l=1}^{Z_n^i(r)}
\frac{1}{Z_n^i(r)}\left(W_n^i\frac{|W_{l,n}^r-1|^2}{\lambda_{0, n-1} U_{0, \infty}(i)}\right)^{\alpha/2}\right]\nonumber\\
&=B\sum_{r=1}^d(\lambda_{0, n-1} U_{0, \infty}(i))^{-\alpha/2}\mathbb{E}_{\xi}(W_n^i)^{\alpha/2}\mathbb{E}_{\xi}|W_{1,n}^r-1|^\alpha.
\end{align}
The last equality follows from the fact that random variables $(W_{l, n}^r)_{l\geq1}$ are i.i.d. and independent of $Z_n^i$ under $\mathbb{P}_\xi.$ We next apply Burkholder's inequality to the martingale difference sequence $(W^i_{n+1}-W^i_{n})$,
\begin{align}\label{eq31}
\sup_{n\geq0}\mathbb{E}_{\xi}|W^i_n-1|^\alpha
\leq C\mathbb{E}_{\xi}\left(\sum_{n=0}^{\infty}|W^i_{n+1}-W^i_{n}|^2\right)^{\alpha/2} \ \ \mathrm{a.s}.
\end{align}
Since \(\alpha/2>1\), Minkowski's inequality yields
\begin{align*}
\left[\mathbb{E}_{\xi}\left(\sum_{n=0}^{\infty}|W^i_{n+1}-W^i_{n}|^2\right)^{\alpha/2}\right]^{2/\alpha}
\leq\sum_{n=0}^{\infty}\left(\mathbb{E}_{\xi}|W^i_{n+1}-W^i_{n}|^{\alpha}\right)^{2/\alpha}.
\end{align*}
Combining these estimates, we obtain
\begin{align}\label{eq32}
\sup_{n\geq0}\mathbb{E}_{\xi}|W^i_n-1|^\alpha\leq C\left[\sum_{n=0}^{\infty}\left(\mathbb{E}_{\xi}|W^i_{n+1}-W^i_{n}|^{\alpha}\right)^{2/\alpha}\right]^{\alpha/2}.
\end{align}
Substituting (\ref{eq30}) into (\ref{eq32}) and using the subadditivity of \(x\mapsto x^{2/\alpha}\), we deduce that
\begin{align}\label{Eq33}
\sup_{n\geq0}\mathbb{E}_{\xi}|W^i_n-1|^\alpha
&\leq C\sup_{n\geq0}\mathbb{E}_{\xi}(W_n^i)^{\alpha/2}\left[\sum_{r=1}^d\sum_{n=0}^{\infty}(\lambda_{0, n-1} U_{0,\infty}(i))^{-1}\left(\mathbb{E}_{\xi}|W_{1,n}^r-1|^\alpha\right)^{2/\alpha}\right]^{\alpha/2}.
\end{align}

We now establish $(iii)$ by induction on the exponent \(\alpha\). For all integer $b\geq1$ and $1\leq i\leq d$, we show that
\begin{align}\label{eq34}
\sup_{n\geq0}\mathbb{E}_{\xi}(W^i_n)^\alpha<\infty  \ \text{a.s.} \ \  \text{if} \ \ \mathbb{E}\log ^{+}\mathbb{E}_{\xi}|W_{1, 0}^i-1|^{\alpha}<\infty, \ \  \forall\alpha\in(2^b,2^{b+1}].
\end{align}
For $b=1$, we consider $\alpha\in(2,2^2]$, so that $\alpha/2\in(1,2]$. Assume that $\mathbb{E}\log ^{+}\mathbb{E}_{\xi}|W_{1, 0}^i-1|^{\alpha}<\infty$, then $\mathbb{E}\log ^{+}(\mathbb{E}_{\xi}|W_{1, 0}^i-1|^{\alpha})^{1/\alpha}<\infty$; moreover the $L^\alpha$ norm $(\mathbb{E}_{\xi}|X|^\alpha)^{1/\alpha}$ is increasing in $\alpha$ and the function $\log^+x$ is increasing in $x$, which implies that $\log^+(\mathbb{E}_{\xi}|X|^{\alpha_1})^{1/\alpha_1}\leq\log^+(\mathbb{E}_{\xi}|X|^{\alpha_2})^{1/\alpha_2}$ if $1\leq \alpha_1\leq \alpha_2.$ Then, for all $1\leq i\leq d,$
\[\mathbb{E}\log ^{+}(\mathbb{E}_{\xi}|W_{1, 0}^i-1|^{\alpha/2})^{2/\alpha}\leq\mathbb{E}\log ^{+}(\mathbb{E}_{\xi}|W_{1, 0}^i-1|^{\alpha})^{1/\alpha}<\infty,\]
so that $\mathbb{E}\log ^{+}\mathbb{E}_{\xi}|W_{1, 0}^i-1|^{\alpha/2}<\infty$. According to our preceding analysis of the case $\alpha\in(1,2]$, we have $\sup_{n\geq0}\mathbb{E}_{\xi}(W^i_n)^{\alpha/2}<\infty$ a.s.

On the other hand, since
$\mathbb{E}\log ^{+}\mathbb{E}_{\xi}|W_{1, 0}^i-1|^{\alpha}<\infty$ implies that $\mathbb{E}\log ^{+}(\mathbb{E}_{\xi}|W_{1, 0}^i-1|^{\alpha})^{2/\alpha}<\infty$, by Lemma \ref{lem7}$(i),$ we get
\begin{align}\label{neq2}
\sum_{r=1}^d\sum_{n=0}^{\infty}\lambda_{0, n-1} U_{0, \infty}(i)^{-1}\left(\mathbb{E}_{\xi}|W_{1,n}^r-1|^\alpha\right)^{2/\alpha}<\infty \ \ \text{a.s.}
\end{align}
So by (\ref{Eq33}), we have (\ref{eq34}) holds for $b=1.$ Now assume that (\ref{eq34}) holds true for some integer $b\geq1.$ Consider $\alpha\in(2^{b+1},2^{b+2}]$. Assume that $\mathbb{E}\log ^{+}\mathbb{E}_{\xi}|W_{1, 0}^i-1|^{\alpha}<\infty$. Since $\alpha/2\in(2^{b},2^{b+1}]$, \eqref{eq34} holds true for $\alpha/2,$ that is, $\sup_{n\geq0}\mathbb{E}_{\xi}(W^i_n)^{\alpha/2}<\infty$ a.s.; moreover, \eqref{neq2} also holds true. From \eqref{Eq33}, we have $\sup_{n\geq0}\mathbb{E}_{\xi}|W_n^i-1|^\alpha<\infty$ a.s. Hence we get (\ref{eq34}) holds true for all positive integer $b.$ This completes the proof of $(ii)\Rightarrow(iii).$

$\mathbf{Step3.}$ Assume that condition $(\mathbf{A})$ holds. We prove that $(iii)\Rightarrow(i).$ Applying Burkholder's inequality to $(W^i_{n+1}-W^i_{n})$, we get, for all $1\leq i\leq d,$
\begin{align}\label{EQ51}
\sup_{n\geq0}\mathbb{E}_{\xi}|W^i_n-1|^\alpha\geq c_\alpha\mathbb{E}_{\xi}\left(\sum_{n=0}^{\infty}|W^i_{n+1}-W^i_{n}|^2\right)^{\alpha/2} \ \ \text{a.s.}
\end{align}
We next derive a lower bound of the conditional moment on the right-hand side. For each fixed $1\leq r\leq d,$ by (\ref{eq1}), we can write
\begin{align*}
W_{n+1}^i-W_n^i=\frac{U_{n, \infty}(r)}{\lambda_{0, n-1} U_{0, \infty}(i)} \sum_{l=1}^{Z_n^i(r)}\left(W_{l, n}^r-1\right)+\sum_{\substack{1 \leq s \leq d \\
s \neq r}} \frac{U_{n, \infty}(s)}{\lambda_{0, n-1} U_{0, \infty}(i)} \sum_{l=1}^{Z_n^i(s)}\left(W_{l, n}^s-1\right).
\end{align*}
To isolate the contribution of type \(r\), consider the \(\sigma\)-field
$$\mathcal{H}_{n,r}=\sigma(\mathcal{F}_n,W_{l,n}^r:l\geq1).$$
Conditional on $\xi$, the random variables
$(W_{l,n}^{s})_{l\geq1}$ are independent and satisfy $\mathbb{E}_{\xi}(W_{l, n}^s-1)=0.$ By the conditional independence between different types, for every $s \neq r,$
\begin{equation*}
\mathbb{E}_{\xi}\left[\sum_{l=1}^{Z_n^i(s)}\left(W_{l, n}^s-1\right) \mid \mathcal{H}_{n,r}\right]
=\sum_{l=1}^{Z_n^i(s)}\mathbb{E}_{\xi}\left[\left(W_{l, n}^s-1\right) \mid \mathcal{F}_n\right]
=\sum_{l=1}^{Z_n^i(s)}\mathbb{E}_{\xi}\left[\left(W_{l, n}^s-1\right)\right]=0.
\end{equation*}
Since $x\mapsto|x|^\alpha$ is convex, by Jensen's inequality,
\begin{align*}
\mathbb{E}_{\xi}&\left[\left|W_{n+1}^i-W_n^i\right|^\alpha \mid \mathcal{H}_{n,r}\right]\\
&\geq\left|\mathbb{E}_{\xi}\left[\frac{U_{n, \infty}(r)}{\lambda_{0, n-1} U_{0, \infty}(i)} \sum_{l=1}^{Z_n^i(r)}\left(W_{l, n}^r-1\right)+\sum_{\substack{1 \leq s \leq d \\
s \neq r}} \frac{U_{n, \infty}(s)}{\lambda_{0, n-1} U_{0, \infty}(i)} \sum_{l=1}^{Z_n^i(s)}\left(W_{l, n}^s-1\right) \mid \mathcal{H}_{n,r}\right]\right|^\alpha\\
&=\left|\frac{U_{n, \infty}(r)}{\lambda_{0, n-1} U_{0, \infty}(i)} \sum_{l=1}^{Z_n^i(r)}\left(W_{l, n}^r-1\right)\right|^\alpha.
\end{align*}
Taking conditional expectations on both sides yields
\begin{equation}\label{EQ52}
\mathbb{E}_{\xi}\left|W_{n+1}^i-W_n^i\right|^\alpha
\geq \frac{U_{n, \infty}(r)^\alpha}{\left(\lambda_{0, n-1} U_{0, \infty}(i)\right)^\alpha} \mathbb{E}_{\xi}\left|\sum_{l=1}^{Z_n^i(r)}\left(W_{l, n}^r-1\right)\right|^\alpha.
\end{equation}
It is not difficult to verify that the sequence $\left\{\sum_{l=1}^k(W_{l, n}^r-1) \mathbf{1}_{\left\{Z_n^i(r) \geq l\right\}}\right\}_{k \geq 0}$ forms a martingale under $\mathbb{P}_{\xi}$ with respect to the filtration $(\mathcal{G}_{n,k})_{k\geq0}$. By Burkholder's inequality,
\begin{equation}\label{EQ53}
\mathbb{E}_{\xi}\left|\sum_{l=1}^{Z_n^i(r)}\left(W_{l, n}^r-1\right)\right|^\alpha\geq c_\alpha \mathbb{E}_{\xi}\left(\sum_{l=1}^{Z_n^i(r)}\left|W_{l, n}^r-1\right|^2\right)^{\alpha / 2}.
\end{equation}

We estimate the right-hand side separately for \(\alpha\geq2\) and \(1<\alpha<2\). For $\alpha\geq2$. Let $\beta \in [2, \alpha]$. By the convexity of the functions $x\mapsto x^{\alpha/\beta}$ and $x\mapsto x^{\beta/2}$, we have, for all $1\leq i,r\leq d,$
\begin{align*}
\mathbb{E}_{\xi}\left(\sum_{l=1}^{Z_n^i(r)}\left|W_{l, n}^r-1\right|^2\right)^{\alpha / 2}
&\geq\left[\mathbb{E}_{\xi}\sum_{l=1}^{Z_n^i(r)}|W_{l, n}^r-1|^\beta\right]^{\frac{\alpha}{\beta}}=\left[M_{0,n-1}(i,r)\mathbb{E}_{\xi}|W_{1, n}^r-1|^\beta\right]^{\frac{\alpha}{\beta}}.
\end{align*}
Combining this estimate with (\ref{EQ52}) and (\ref{EQ53}), we deduce, for all $1\leq i,r\leq d,$
\begin{align*}
\mathbb{E}_{\xi}\left|W_{n+1}^i-W_n^i\right|^\alpha
\geq c_\alpha \frac{U_{n, \infty}(r)^\alpha M_{0,n-1}(i,r)^{\frac{\alpha}{\beta}}}{\left(\lambda_{0, n-1} U_{0, \infty}(i)\right)^\alpha} \left(\mathbb{E}_{\xi}|W_{1, n}^r-1|^\beta\right)^{\frac{\alpha}{\beta}}.
\end{align*}
This bound holds for every \(1\leq r\leq d\). Summing over \(r\) and using (\ref{9.26eq2}), for all $1\leq i\leq d,$
\begin{align}\label{EQ56}
d\mathbb{E}_{\xi}\left|W_{n+1}^i-W_n^i\right|^\alpha
&\geq c_\alpha \sum_{r=1}^d\frac{U_{n, \infty}(r)^\alpha M_{0,n-1}(i,r)^{\frac{\alpha}{\beta}}}{\left(\lambda_{0, n-1} U_{0, \infty}(i)\right)^\alpha} \left(\mathbb{E}_{\xi}|W_{1, n}^r-1|^\beta\right)^{\frac{\alpha}{\beta}}\nonumber\\
&\geq \frac{c_\alpha}{(dD^2)^\alpha}\sum_{r=1}^dM_{0,n-1}(i,r)^{\frac{\alpha}{\beta}-\alpha}\left(\mathbb{E}_{\xi}|W_{1, n}^r-1|^\beta\right)^{\frac{\alpha}{\beta}}.
\end{align}
On the other hand, since \(\alpha/2\geq1\),
\[\left(\sum_{n=0}^{\infty}|W_{n+1}^i-W_n^i|^2\right)^{\alpha/2}\geq\sum_{n=0}^{\infty}|W_{n+1}^i-W_n^i|^\alpha.\]
Together with (\ref{EQ51}) and (\ref{EQ56}), this gives
\begin{align*}
\sup_{n\geq0}\mathbb{E}_{\xi}|W^i_n-1|^\alpha
&\geq c_\alpha\sum_{n=0}^{\infty}\mathbb{E}_{\xi}|W^i_{n+1}-W^i_{n}|^\alpha\\
&\geq \frac{c_\alpha^2}{d^{\alpha+1}D^{2\alpha}}\sum_{r=1}^d\sum_{n=0}^{\infty}M_{0,n-1}(i,r)^{\alpha/\beta - \alpha}\left(\mathbb{E}_{\xi}|W_{1, n}^r-1|^\beta\right)^{\frac{\alpha}{\beta}} \ \ \text{a.s.}
\end{align*}
Since the left-hand side is finite by $(iii),$ it follows that, for all $1\leq i,r\leq d,$
\begin{equation}\label{10.17eq1}
\sum_{n=0}^{\infty} M_{0,n-1}(i,r)^{\alpha/\beta - \alpha} \left(\mathbb{E}_\xi |W^r_{1,n} - 1|^\beta\right)^{\alpha/\beta} < \infty \qquad \text{a.s.}
\end{equation}
We now transfer this estimate to the normalized offspring moments. By definition of $W_{l, n}^r$ and (\ref{EQ35}), for all \(1\le r,j\le d\) and \(n\ge0\),
\[
\frac{N_{1,n}^r(j)}{M_n(r,j)}
\le dD^2 W_{1,n}^r.
\]
Hence, using (\ref{9.25eq1}), we obtain
\begin{align}\label{10.17eq3}
\left[
\mathbb E_\xi
\left(
\frac{N_{1,n}^r(j)}{M_n(r,j)}
\right)^\beta
\right]^{\alpha/\beta}
\le
C\left[
1+
\left(
\mathbb E_\xi|W_{1,n}^r-1|^\beta
\right)^{\alpha/\beta}
\right].
\end{align}
Since \(\alpha/\beta-\alpha<0\), Lemma \ref{lem5}$(ii)$ implies that
\[
\sum_{n=0}^{\infty}
M_{0,n-1}(i,r)^{\alpha/\beta-\alpha}
<\infty
\qquad\mathrm{a.s.}
\]
Combining this with (\ref{10.17eq1}) and (\ref{10.17eq3}), we obtain
\[
\begin{aligned}
\sum_{n=0}^{\infty}
M_{0,n-1}(i,r)^{\alpha/\beta-\alpha}
\left[
\mathbb E_\xi
\left(
\frac{N_{1,n}^r(j)}{M_n(r,j)}
\right)^\beta
\right]^{\alpha/\beta}
<\infty
\qquad\mathrm{a.s.}
\end{aligned}
\]
We therefore apply the converse part of Lemma \ref{lem7}$(ii)$ to conclude that
\[
\mathbb E\log^+
\left[
\mathbb E_\xi
\left(
\frac{Z_1^r(j)}{M_0(r,j)}
\right)^\beta
\right]^{\alpha/\beta}
<\infty.
\]
Since
$
\mathbb E_\xi
\left(
\frac{Z_1^r(j)}{M_0(r,j)}
\right)^\beta
\ge1,
$
we obtain
$
\mathbb E\log
\mathbb E_\xi
\left(
\frac{Z_1^r(j)}{M_0(r,j)}
\right)^\beta
<\infty.
$
In particular, taking \(\beta=\alpha\) yields
$$
\mathbb E\log
\mathbb E_\xi
\left(
\frac{Z_1^r(j)}{M_0(r,j)}
\right)^\alpha
<\infty, \ \forall1\le r,j\le d.
$$
Thus $(i)$ holds when \(\alpha\geq2\).

For $1<\alpha<2.$ Set $$\Lambda^i=\sum_{n=0}^\infty\left(\lambda_{0, n-1} U_{0, \infty}(i)\right)^{-1}.$$ By Lemma \ref{lem5} $(i)$, $0<\Lambda^i<\infty$
 a.s. Since \(x\mapsto x^{\alpha/2}\) is concave, Jensen's inequality gives
\begin{align*}
\left(\frac{1}{\Lambda^i}\sum_{n=0}^\infty|W_{n+1}^i-W_n^i|^2\right)^{\alpha/2}
&\geq\sum_{n=0}^\infty \frac{\left(\lambda_{0, n-1} U_{0,\infty}(i)\right)^{-1}}{\Lambda^i}\left[\frac{\left|W_{n+1}^i-W_n^i\right|^2}{\left(\lambda_{0, n-1} U_{0, \infty}(i)\right)^{-1}}\right]^{\alpha/2}\\
&=\frac{1}{\Lambda^i}\sum_{n=0}^\infty\left(\lambda_{0, n-1} U_{0, \infty}(i)\right)^{-(1-\alpha / 2)}\left|W_{n+1}^i-W_n^i\right|^\alpha .
\end{align*}
Consequently,
\begin{align*}
\left(\sum_{n=0}^\infty\left|W_{n+1}^i-W_n^i\right|^2\right)^{\alpha/2}
\geq\left(\Lambda^i\right)^{\alpha/2-1}\sum_{n=0}^\infty\left(\lambda_{0, n-1} U_{0, \infty}(i)\right)^{-(1-\alpha / 2)}\left|W_{n+1}^i-W_n^i\right|^\alpha .
\end{align*}
Combining this  with (\ref{EQ51}), we obtain
\begin{align}\label{EQ12}
\sum_{n=0}^\infty&\left(\lambda_{0, n-1} U_{0, \infty}(i)\right)^{-(1-\alpha / 2)}
\mathbb{E}_{\xi}\left|W_{n+1}^i-W_n^i\right|^\alpha\nonumber\\
&\leq \left(\Lambda^i\right)^{1-\alpha/2}\mathbb{E}_{\xi}\left(\sum_{n=0}^\infty\left|W_{n+1}^i-W_n^i\right|^2\right)^{\alpha/2}
<\infty \ \ \mathrm{a.s.}
\end{align}
We next establish a lower bound for the moments of the martingale increments. By (\ref{EQ52}) and (\ref{EQ53}), we need to derive a lower bound for the right-hand side of (\ref{EQ53}). Since $1<\alpha<2,$ by the elementary inequality $(x_1+\cdots+x_n)^a \geq n^{a-1}(x_1^a+\cdots+x_n^a)$ for $x_1, \cdots, x_n \geq 0,0<a<1$, we deduce
\begin{align}\label{EQ54}
\mathbb{E}_{\xi}\left(\sum_{l=1}^{Z_n^i(r)}\left|W_{l, n}^r-1\right|^2\right)^{\alpha / 2}
&\geq\mathbb{E}_{\xi}Z_n^i(r)^{\alpha/2}\mathbb{E}_{\xi}|W_{1, n}^r-1|^\alpha.
\end{align}
It remains to  bound $\mathbb{E}_{\xi}Z_n^i(r)^{\alpha/2}$ from below. By \eqref{9.26eq1} and assumption $(iii),$
\begin{align*}
\mathbb{E}_{\xi}\left(\frac{Z_n^i(r)}{M_{0, n-1}(i, r)}\right)^\alpha & \leq\left(d D^2\right)^\alpha \mathbb{E}_{\xi}\left(W_n^i\right)^\alpha \leq\left(d D^2\right)^\alpha \sup _{n \geq 0} \mathbb{E}_{\xi}\left(W_n^i\right)^\alpha <\infty \ \ \mathrm{a.s.}
\end{align*}
Since
$$
\begin{aligned}
1=\mathbb{E}_{\xi}\left[\frac{Z_n^i(r)}{M_{0, n-1}(i, r)} \mathbf{1}_{\left\{Z_n^i(r) / M_{0, n-1}(i, r)<1 / 2\right\}}\right] +\mathbb{E}_{\xi}\left[\frac{Z_n^i(r)}{M_{0, n-1}(i, r)} \mathbf{1}_{\left\{Z_n^i(r) / M_{0, n-1}(i, r) \geq 1 / 2\right\}}\right] ,
\end{aligned}
$$
we have
$$
\mathbb{E}_{\xi}\left[\frac{Z_n^i(r)}{M_{0, n-1}(i, r)} \mathbf{1}_{\left\{Z_n^i(r) / M_{0, n-1}(i, r) \geq 1 / 2\right\}}\right]\geq\frac{1}{2}.
$$
Applying H\"{o}lder's inequality,
\begin{align*}
 \mathbb{P}_{\xi}\left(\frac{Z_n^i(r)}{M_{0, n-1}(i, r)} \geq \frac{1}{2}\right)
& \geq 2^{-\alpha /(\alpha-1)}\left[\mathbb{E}_{\xi}\left(\frac{Z_n^i(r)}{M_{0, n-1}(i, r)}\right)^\alpha\right]^{-1 /(\alpha-1)}\\
&\geq2^{-\alpha /(\alpha-1)}\left(d D^2\right)^{-\alpha /(\alpha-1)}\left[\sup _{n \geq 0} \mathbb{E}_{\xi}\left(W_n^i\right)^\alpha\right]^{-1 /(\alpha-1)}.
\end{align*}
Moreover, Markov's inequality gives
\begin{align*}
 \mathbb{P}_{\xi}\left(\frac{Z_n^i(r)}{M_{0, n-1}(i, r)} \geq \frac{1}{2}\right)\leq 2^{\alpha/2}\mathbb{E}_{\xi}\left(\frac{Z_n^i(r)}{M_{0, n-1}(i, r)}\right)^{\alpha / 2}.
\end{align*}
Combining these inequalities, we deduce that
\begin{align*}
\mathbb{E}_{\xi}\left(\frac{Z_n^i(r)}{M_{0, n-1}(i, r)}\right)^{\alpha / 2}\geq2^{-\alpha/2-\alpha /(\alpha-1)}\left(d D^2\right)^{-\alpha /(\alpha-1)}\left[\sup _{n \geq 0} \mathbb{E}_{\xi}\left(W_n^i\right)^\alpha\right]^{-1 /(\alpha-1)}.
\end{align*}
Therefore, we get
\begin{align*}
\mathbb{E}_{\xi}Z_n^i(r)^{\alpha/2}\geq C^i(\xi)M_{0,n-1}(i,r)^{\alpha/2},
\end{align*}
where $$C^i(\xi)=2^{-\alpha/2-\alpha /(\alpha-1)}\left(d D^2\right)^{-\alpha /(\alpha-1)}\left[\sup _{n \geq 0} \mathbb{E}_{\xi}\left(W_n^i\right)^\alpha\right]^{-1 /(\alpha-1)}$$
is strictly positive and finite a.s. Substituting this lower bound into (\ref{EQ54}) and then applying (\ref{EQ52})-(\ref{EQ53}), we obtain
\begin{align}\label{10.17eq2}
\mathbb{E}_{\xi}\left|W_{n+1}^i-W_n^i\right|^\alpha
\geq c_\alpha C^i(\xi)\frac{U_{n, \infty}(r)^\alpha M_{0,n-1}(i,r)^{\alpha/2}}{\left(\lambda_{0, n-1} U_{0, \infty}(i)\right)^\alpha}\mathbb{E}_{\xi}|W_{1, n}^r-1|^\alpha.
\end{align}
To simplify the matrix factor, recall from (\ref{EQ32}) that, for all $1\leq i,j,r\leq d,$
$$\frac{1}{D}M_{0,n-1}(i,r)\le M_{0,n-1}(i,j)\le D\,M_{0,n-1}(i,r).$$
Multiplying by $U_{n,\infty}(r)$, summing over $r$, and using $\sum_{r=1}^d U_{n,\infty}(r)=1$, we obtain
$$\frac{1}{D}\sum_{r=1}^d M_{0,n-1}(i,r)U_{n,\infty}(r)\le M_{0,n-1}(i,j)\le D\sum_{r=1}^d M_{0,n-1}(i,r)U_{n,\infty}(r).$$
By the fact $M_{0,n-1}U_{n,\infty}=\lambda_{0,n-1}U_{0,\infty},$
$$\frac{1}{D}\lambda_{0,n-1}U_{0,\infty}(i)\le M_{0,n-1}(i,j)\le D\lambda_{0,n-1}U_{0,\infty}(i).$$
Together with \eqref{EQ34}, which gives \(U_{n,\infty}(r)\geq1/(dD)\), inequality (\ref{10.17eq2}) implies
\begin{align}\label{EQ15}
\mathbb{E}_{\xi}\left|W_{n+1}^i-W_n^i\right|^\alpha
&\geq \frac{c_\alpha C^i(\xi)}{(dD^2)^\alpha}\left(\lambda_{0, n-1} U_{0, \infty}(i)\right)^{-\alpha/2}\mathbb{E}_{\xi}|W_{1, n}^r-1|^\alpha \ \ \mathrm{a.s.}
\end{align}
Combining (\ref{EQ12}) and (\ref{EQ15}), we obtain, for all $1\leq i,r\leq d,$
\begin{align*}
\sum_{n=0}^\infty\left(\lambda_{0, n-1} U_{0, \infty}(i)\right)^{-1}\mathbb{E}_{\xi}|W_{1, n}^r-1|^\alpha<\infty \ \ \mathrm{a.s.}
\end{align*}
Finally, by (\ref{10.17eq3}) with \(\beta=\alpha\) and Lemma \ref{lem5}$(i),$ for all $1\leq i,r\leq d,$
\begin{align*}
\sum_{n=0}^\infty\left(\lambda_{0, n-1} U_{0, \infty}(i)\right)^{-1}\mathbb E_\xi
\left(
\frac{N_{1,n}^r(j)}{M_n(r,j)}
\right)^\alpha<\infty \ \ \mathrm{a.s.}
\end{align*}
Since the normalized offspring moments form an i.i.d. environmental sequence, the converse part of Lemma \ref{lem7}$(i)$ yields
$$
\mathbb E\log
\mathbb E_\xi
\left(
\frac{Z_1^r(j)}{M_0(r,j)}
\right)^\alpha
<\infty,  \ \forall1\le r,j\le d.
$$
This establishes $(i)$ for \(1<\alpha<2\), and hence completes the proof of $(iii)\Rightarrow(i).$

$\mathbf{Step4.}$ We first prove $(iii)\Rightarrow(iv)$. Recall that \((W_n^i)\) is a non-negative martingale under \(\mathbb P_\xi\) and converges a.s. to \(W^i\). Since \(\alpha>1\), the uniform \(L^\alpha(\mathbb P_\xi)\)-boundedness implies that \((W_n^i)\) is uniformly integrable under \(\mathbb P_\xi\). Consequently,
\[
\mathbb E_\xi W^i
=
\lim_{n\to\infty}\mathbb E_\xi W_n^i
=1
\qquad\mathrm{a.s.}
\]
By Fatou's lemma,
\[
\begin{aligned}
\mathbb E_\xi(W^i)^\alpha
&\le
\liminf_{n\to\infty}
\mathbb E_\xi(W_n^i)^\alpha\le
\sup_{n\ge0}\mathbb E_\xi(W_n^i)^\alpha
<\infty
\qquad\mathrm{a.s.}
\end{aligned}
\]
Moreover, Jensen's inequality gives
\[
\mathbb E_\xi(W^i)^\alpha
\ge
(\mathbb E_\xi W^i)^\alpha
=1.
\]
Therefore,
\[
0<\mathbb E_\xi(W^i)^\alpha<\infty
\qquad\mathrm{a.s.},
\]
which proves \((iv)\).

Conversely, assume that condition \((\mathbf{A})\) holds and that \((iv)\) is satisfied. Since
$
\mathbb P_\xi(W^i>0)>0 \ \mathrm{a.s.},
$
the limit \(W^i\) is non-degenerate for all \(1\leq i\leq d\). The Kesten-Stigum theorem therefore yields $\mathbb E_\xi W^i=1 \ \mathrm{a.s.}$ For each fixed \(n\ge0\), the Fatou's lemma and the martingale property imply
\[\begin{aligned}\mathbb E_\xi(W^i\mid\mathcal F_n)\le
\liminf_{m\to\infty}\mathbb E_\xi(W_m^i\mid\mathcal F_n)=W_n^i.\end{aligned}\]
On the other hand, $\mathbb E_\xi W_n^i=\mathbb E_\xi W^i=1.$ Hence the preceding inequality must be an equality, and therefore
$W_n^i=\mathbb E_\xi(W^i\mid\mathcal F_n).$
Applying Jensen's inequality, we obtain
\[
\begin{aligned}
\mathbb E_\xi(W_n^i)^\alpha
&=
\mathbb E_\xi
\left[
\left(
\mathbb E_\xi(W^i\mid\mathcal F_n)
\right)^\alpha
\right]\\
&\le
\mathbb E_\xi
\left[
\mathbb E_\xi\left((W^i)^\alpha\mid\mathcal F_n\right)
\right]=
\mathbb E_\xi(W^i)^\alpha.
\end{aligned}
\]
It follows that
\[
\sup_{n\ge0}
\mathbb E_\xi(W_n^i)^\alpha
\le
\mathbb E_\xi(W^i)^\alpha
<\infty
\quad\text{a.s.}
\]
This proves $(iii)$ and completes the proof of Theorem \ref{Thm1}.

\section{Proof of Theorem \ref{thm3}}\label{sec:proof-rates}
The proof of Theorem \(\ref{thm3}\) builds on the double martingale structure and moment estimates developed in Section 3. Following the approach of Huang and Liu \cite{HL2014} for the single-type case, we study the exponential convergence rate through weighted series of martingale differences. The main difficulty in the multi-type setting lies in controlling these series, whose bounds involve products of random mean matrices. The required estimates differ substantially between \(1<\alpha\leq2\) and \(\alpha>2\). For \(1<\alpha\leq2\), the concavity of \(x\mapsto x^{\alpha/2}\) leads to estimates involving the individual entries \(M_{0,n-1}(i,r)\), and an auxiliary exponent \(\beta\in[\alpha,2]\) is introduced to obtain the desired convergence rates. In contrast, for \(\alpha>2\), the convexity of \(x\mapsto x^{\alpha/2}\), together with the quenched \(L^{\alpha/2}\)-boundedness of the fundamental martingale, yields estimates involving \(\lambda_{0,n-1}U_{0,\infty}(i)\). For the converse, we combine the lower moment estimates from Section 3 with the asymptotic growth of the random matrix products to derive necessary restrictions on the admissible rates.

To study the quenched $L^\alpha$ convergence rate of $W_n^i$, for $1\leq i\leq d,$ we consider the following series:
$$
\begin{gathered}
A^i(\rho)=\sum_{n=0}^{\infty} \rho^n\left(W^i-W_n^i\right), \ \rho>1, \\
\hat{A}_n^i=\hat{A}_n^i(\rho)=\sum_{k=0}^n \rho^k\left(W_{k+1}^i-W_k^i\right),\
\hat{A}^i(\rho)=\sum_{n=0}^{\infty} \rho^n\left(W_{n+1}^i-W_n^i\right)=\lim _{n \rightarrow \infty} \hat{A}_n^i, \quad\rho \geq 1.
\end{gathered}
$$
The convergence of $A^i(\rho)$ and $\hat{A}^i(\rho)$ is related by the following lemma.
\begin{lem}[\cite{AIPR2009}, Lemma 3.1]\label{newlem3}
Let $\alpha > 1$ and $\rho > 1$. The series $A^i(\rho)$ converges a.s.\ (resp.\ in $L^\alpha$) if and only if the same is true for the series $\hat{A}^i(\rho)$.
\end{lem}
For each fixed $\rho>1$, the series $A^i(\rho)$ and $\hat{A}^i(\rho)$ therefore have the same convergence behavior, both a.s. and in $L^\alpha$. Moreover, if $A^i(\rho)$ converges a.s. (respectively, in $L^\alpha$), then $\rho^n(W^i-W_n^i)\rightarrow0$ a.s. (respectively, in $L^\alpha$). It thus suffices to establish $L^\alpha$ convergence of $\hat{A}^i(\rho)$. Since $(W_n^i;\mathcal{F}_{n})$ is a martingale, so is $(\hat{A}_n^i;\mathcal{F}_{n+1})$. By the martingale convergence theorem, convergence of $\hat{A}^i(\rho)$ follows from a uniform bound on the $\alpha$-th moments of $\hat{A}^i_n$. We obtain this bound by applying Burkholder's inequality to the martingale difference sequences $(\hat{A}^i_{n+1}-\hat{A}^i_{n})$ and $(D_{n,k}^i-D_{n,k-1}^i)$. This approach follows Alsmeyer et al. \cite{AIPR2009} and Huang and Liu \cite{HL2014}, who studied exponential $L^\alpha$ convergence rates for fundamental martingales in branching random walks and single-type branching processes in random environments, respectively.

\subsection{Quenched moments of $\hat{A}_n^i$}
\begin{lem}\label{lem10}
(Case $1<\alpha\leq2$). Assume that (\ref{eq27}) and the Furstenberg-Kesten condition $\mathbf{(A)}$ hold. Let $1<\alpha\leq2$ and $\rho\geq1.$ Suppose that, for some \(\beta\in[\alpha,2]\),
$$
\mathbb{E} \log \mathbb{E}_{\xi}(W_1^i)^\beta<\infty \quad \forall 1\leq i\leq d, \quad \text { and } \quad \rho<\exp\left\{\left(1-\frac{1}{\beta}\right)\gamma\right\}.
$$
 Then, for all $1\leq i\leq d,$
\begin{align}\label{EQ13}
\sup_n\mathbb{E}_{\xi}|\hat{A}_n^i|^\alpha<\infty \ \  \mathrm{a.s.}
\end{align}
Conversely, if $\mathbb{E}|\log\mathbb{E}_{\xi}|W_{1}^i-1|^\alpha|<\infty$ for all $1\leq i\leq d$ and $(\ref{EQ13})$ holds, then $\rho\leq\exp\{\gamma/2\}.$
\end{lem}
\begin{proof}
We first prove the sufficient condition. Applying Burkholder's inequality to the martingale difference sequence $(\hat{A}^i_{n+1}-\hat{A}^i_{n})$ and using the subadditivity of $x\rightarrow x^{\alpha/2}$, we have that for all $1\leq i\leq d,$
\begin{align}\label{10.18eq1}
\sup_{n}\mathbb{E}_{\xi}|\hat{A}^i_n|^\alpha
&\leq C_\alpha^\alpha\mathbb{E}_{\xi}\left(\sum_{n=0}^{\infty}|\hat{A}^i_{n+1}-\hat{A}^i_{n}|^2\right)^{\alpha/2}\nonumber\\
&\leq C\left(\sum_{n=0}^{\infty}\rho^{2n}\mathbb{E}_{\xi}|W^i_{n+1}-W^i_{n}|^2\right)^{\alpha/2}
\leq C\sum_{n=0}^{\infty}\rho^{n\alpha}\mathbb{E}_{\xi}|W^i_{n+1}-W^i_{n}|^\alpha \ \ \mathrm{a.s.}
\end{align}
We next estimate the moments of the martingale increments. Let $\beta\in[\alpha,2]$, by the subadditivity of $x^{\beta/2}$ and the concavity of $x^{\alpha/\beta}$, we get
\begin{align*}
\mathbb{E}_{\xi}\left(\sum_{l=1}^{Z_{n}^i(r)}
\left(\frac{|W_{l,n}^r-1|}{M_{0,n-1}(i,r)}\right)^2\right)^{\alpha/2}
&\leq \mathbb{E}_{\xi}\left(\sum_{l=1}^{Z_{n}^i(r)}
\left|\frac{W_{l,n}^r-1}{M_{0,n-1}(i,r)}\right|^\beta\right)^{\alpha/\beta}\nonumber\\
&\leq \left(\mathbb{E}_{\xi}\sum_{l=1}^{Z_{n}^i(r)}
\left|\frac{W_{l,n}^r-1}{M_{0,n-1}(i,r)}\right|^\beta\right)^{\alpha/\beta}\nonumber\\
&=(M_{0,n-1}(i,r))^{\alpha/\beta-\alpha}(\mathbb{E}_{\xi}|W_{1,n}^r-1|^\beta)^{\alpha/\beta},
\end{align*}
where the last equality follows from the conditional independence of the offspring variables and \(Z_n^i(r)\), together with
$\mathbb E_\xi Z_n^i(r)=M_{0,n-1}(i,r).$ On the other hand, applying the Burkholder's inequality to the martingale difference sequence $(D_{n,k}^i-D_{n,k-1}^i)$ and using the convexity of $x^{2}$ ($\sum_{r=1}^d\frac{M_{0,n-1}(i,r)U_{n,\infty}(r)}{\lambda_{0, n-1} U_{0, \infty}(i)}=1$), we get
\begin{align*}
\mathbb{E}_{\xi}\left(\left|W_{n+1}^i-W_n^i\right|^{\alpha}\right)
&\leq B\mathbb{E}_{\xi}\left(\sum_{k=1}^{\infty}\left|\sum_{r=1}^d\frac{U_{n,\infty}(r)}{\lambda_{0, n-1} U_{0, \infty}(i)}(W_{k,n}^r-1)\mathbf{1}_{\{Z_n^i(r)\geq k\}}\right|^2\right)^{\alpha/2}\nonumber\\
&\leq B\mathbb{E}_{\xi}\left(\sum_{r=1}^d\frac{M_{0,n-1}(i,r)U_{n,\infty}(r)}{\lambda_{0, n-1} U_{0, \infty}(i)}\sum_{l=1}^{Z_n^i(r)}\left(\frac{|W_{l,n}^r-1|}{M_{0,n-1}(i,r)}\right)^2\right)^{\alpha/2}\nonumber\\
&\leq B\sum_{r=1}^d\mathbb{E}_{\xi}\left(\sum_{l=1}^{Z_{n}^i(r)}\left(\frac{|W_{l,n}^r-1|}{M_{0,n-1}(i,r)}\right)^2\right)^{\alpha/2}\nonumber\\
&\leq B\sum_{r=1}^d(M_{0,n-1}(i,r))^{\alpha/\beta-\alpha}(\mathbb{E}_{\xi}|W_{1,n}^r-1|^\beta)^{\alpha/\beta}.
\end{align*}
Combining this and (\ref{10.18eq1}),
\begin{align}\label{EQ7}
\sup_{n}\mathbb{E}_{\xi}|\hat{A}^i_n|^\alpha
&\leq C\sum_{r=1}^d\sum_{n=0}^{\infty}\rho^{n\alpha}M_{0,n-1}(i,r)^{\alpha/\beta-\alpha}
(\mathbb{E}_{\xi}|W_{1,n}^r-1|^\beta)^{\alpha/\beta}.
\end{align}
It remains to show that the series on the right-hand side converges a.s.
The assumption $\mathbb{E}\log\mathbb{E}_{\xi}(W _{1}^r)^\beta<\infty$ implies $$\mathbb{E}\log^+(\mathbb{E}_{\xi}|W_{1,0}^r-1|^\beta)^{\alpha/\beta}<\infty.$$ By stationarity and ergodicity, the logarithmic integrability above gives
$$
\lim_{n\to\infty}
\frac1n\log^+
\left(
\mathbb E_\xi|W_{1,n}^r-1|^\beta
\right)^{\alpha/\beta}
=0 \quad\text{a.s.}
$$
Moreover, Lemma \ref{lem5}$(ii)$ yields
$$
\lim_{n\to\infty}\frac1n
\log M_{0,n-1}(i,r)=\gamma
\quad\text{a.s.}
$$
Consequently,
\begin{align*}
\limsup_{n\rightarrow\infty}\frac{1}{n}&\log\left[\rho^{n\alpha}(M_{0,n-1}(i,r))^{\alpha/\beta-\alpha}
\max\{(\mathbb{E}_{\xi}|W_{1,n}^r-1|^\beta)^{\alpha/\beta},1\}\right]\\
&=\alpha\log\rho+\left(\frac{\alpha}{\beta}-\alpha\right)\gamma<0 \ \ \mathrm{a.s}.
\end{align*}
The root test yields
$$\sum_{n=0}^{\infty}\rho^{n\alpha}(M_{0,n-1}(i,r))^{\alpha/\beta-\alpha}
(\mathbb{E}_{\xi}|W_{1,n}^r-1|^\beta)^{\alpha/\beta}<\infty \ \ \text{a.s.} \ \ \forall1\leq i,r\leq d,$$
this gives $\sup_{n}\mathbb{E}_{\xi}|\hat{A}^i_n|^\alpha<\infty$  a.s. for all $1\leq i\leq d.$ This proves the sufficient condition.

We now prove the converse. Suppose that (\ref{EQ13}) holds. Applying the lower bound of Burkholder's inequality to  $(\hat{A}^i_{n+1}-\hat{A}^i_{n})$, we have, for all $1\leq i\leq d,$
\begin{align}\label{EQ57}
c_\alpha\mathbb{E}_{\xi}\left(\sum_{n=0}^{\infty}\rho^{2n}|W^i_{n+1}-W^i_{n}|^2\right)^{\alpha/2}
\leq\sup_{n}\mathbb{E}_{\xi}|\hat{A}^i_n|^\alpha<\infty \ \ \mathrm{a.s.}
\end{align}
For any $t>0,$ let
$$\Lambda^i_t=\sum_{n=0}^\infty[\lambda_{0, n-1} U_{0, \infty}(i)]^{-t}.$$
By Lemma \ref{lem7}$(i)$, $0<\Lambda^i_t<\infty$ a.s. Since \(x\mapsto x^{\alpha/2}\) is concave, Jensen's inequality gives
\begin{align*}
\left(\frac{1}{\Lambda^i_t}\sum_{n=0}^\infty\rho^{2n}\left|W_{n+1}^i-W_n^i\right|^2\right)^{\alpha/2}
&\geq\sum_{n=0}^\infty \frac{\left(\lambda_{0, n-1} U_{0, \infty}(i)\right)^{-t}}{\Lambda^i_t}\left[\frac{\rho^{2n}\left|W_{n+1}^i-W_n^i\right|^2}{\left(\lambda_{0, n-1} U_{0, \infty}(i)\right)^{-t}}\right]^{\alpha/2}\\
&=\frac{1}{\Lambda^i_t}\sum_{n=0}^\infty\left(\lambda_{0, n-1} U_{0, \infty}(i)\right)^{-t(1-\alpha / 2)}\rho^{n\alpha}\left|W_{n+1}^i-W_n^i\right|^\alpha .
\end{align*}
Combining this inequality with (\ref{EQ57}), we obtain
\begin{align*}
\sum_{n=0}^\infty&\left(\lambda_{0, n-1} U_{0, \infty}(i)\right)^{-t(1-\alpha / 2)}
\rho^{n\alpha}\mathbb{E}_{\xi}\left|W_{n+1}^i-W_n^i\right|^\alpha\nonumber\\
& \ \ \ \ \ \ \ \ \ \ \ \leq \left(\Lambda^i_t\right)^{1-\alpha/2}\mathbb{E}_{\xi}\left(\sum_{n=0}^\infty\rho^{2n}\left|W_{n+1}^i-W_n^i\right|^2\right)^{\alpha/2}
<\infty \ \ \mathrm{a.s.}
\end{align*}
Recall the lower bound in (\ref{EQ15}) for the case $1<\alpha<2$, the left hand side of the above inequality can be further written as
\begin{align}\label{EQ55}
\sum_{n=0}^\infty\lambda_{0, n-1} U_{0, \infty}(i)^{-\alpha/2-t(1-\alpha / 2)}\rho^{n\alpha}\mathbb{E}_{\xi}|W_{1, n}^r-1|^\alpha<\infty \ \ \mathrm{a.s.}
\end{align}
Set $s=\frac{\alpha}{2}+t(1-\frac{\alpha}{2}).$
The convergence of the series in (\ref{EQ55}) implies
\begin{equation*}
\limsup _{n \rightarrow \infty}\frac{1}{n}\log\left[\rho^{n \alpha}\left(\lambda_{0, n-1} U_{0, \infty}(i)\right)^{-s} \mathbb{E}_{\xi}|W_{1, n}^r-1|^\alpha\right] \leq 0 \quad \text { a.s. }
\end{equation*}
Therefore
\begin{equation*}
\limsup _{n \rightarrow \infty}\frac{1}{n}\log\rho^{n \alpha}-\limsup _{n \rightarrow \infty}\frac{s}{n}\log\left(\lambda_{0, n-1} U_{0, \infty}(i)\right)+\limsup _{n \rightarrow \infty}\frac{1}{n}\log\mathbb{E}_{\xi}|W_{1, n}^r-1|^\alpha \leq 0 \quad \text { a.s. }
\end{equation*}
By Lemma \ref{lem5}$(i)$,
$\lim_{n\to\infty}
\frac1n
\log(\lambda_{0,n-1}U_{0,\infty}(i))
=\gamma$ a.s.
Moreover, the logarithmic integrability assumption and the ergodic theorem yield
\begin{align*}
\lim_{n\rightarrow\infty}\frac{\log\mathbb{E}_{\xi}|W_{1, n}^r-1|^\alpha}{n}
&=\lim_{n\rightarrow\infty}\frac{1}{n} \sum_{k=0}^n \log \mathbb{E}_{\xi}|W_{1, k}^r-1|^\alpha-\lim_{n\rightarrow\infty}\frac{1}{n} \sum_{k=0}^{n-1} \log \mathbb{E}_{\xi}|W_{1, k}^r-1|^\alpha\\
&=0 \quad \mathrm{a.s.}
\end{align*}
Consequently, $\alpha \log \rho - s\gamma \leq 0,$ and hence
\begin{equation*}
\rho \leq \exp\left\{\left[\frac{\alpha}{2} + t\left(1 - \frac{\alpha}{2}\right)\right]\frac{\gamma}{\alpha}\right\}.
\end{equation*}
Letting $t\rightarrow0$, we obtain
\begin{equation*}
\rho \leq \exp\left\{\frac{\gamma}{2}\right\}.
\end{equation*}
For $\alpha = 2$, the same result follows directly because $s = 1$. This completes the proof of Lemma \ref{lem10}.
\end{proof}

\begin{lem}\label{lem11}
(Case $\alpha>2$). Assume that the conditions (\ref{eq46}) and (\ref{eq27}) hold. Let $\alpha>2$ and $\rho\geq1.$ If $$
\mathbb{E}\log\mathbb{E}_{\xi}(W^i_1)^\alpha<\infty \quad \forall 1\leq i\leq d, \quad \text {and} \quad \rho<\exp\left\{\frac{1}{2}\gamma\right\}.
$$
Then $(\ref{EQ13})$ holds.

Conversely, assume in addition that condition $(\mathbf{A})$ holds. If, for some \(\beta\in[2,\alpha]\), $\mathbb{E}|\log\mathbb{E}_{\xi}|W_{1}^i-1|^\beta|<\infty$ for all $1\leq i\leq d$, and $(\ref{EQ13})$ holds, then $\rho\leq\exp\{(1-1/\beta)\gamma\}.$
\end{lem}
\begin{proof}
We first establish the sufficient condition. Since \(\alpha>2\), Minkowski's inequality in \(L^{\alpha/2}(\mathbb P_\xi)\) yields
\begin{align*}
\left[\mathbb{E}_{\xi}\left(\sum_{n=0}^{\infty}\rho^{2n}|W^i_{n+1}-W^i_{n}|^2\right)^{\alpha/2}\right]^{2/\alpha}
\leq\sum_{n=0}^{\infty}\rho^{2n}\left[\mathbb{E}_{\xi}|W^i_{n+1}-W^i_{n}|^{\alpha}\right]^{2/\alpha}.
\end{align*}
Applying Burkholder's inequality to $(\hat{A}^i_{n+1}-\hat{A}^i_{n})$, we obtain
\begin{align*}
\sup_{n}\mathbb{E}_{\xi}|\hat{A}^i_n|^\alpha
\leq C\mathbb{E}_{\xi}\left(\sum_{n=0}^{\infty}|\hat{A}^i_{n+1}-\hat{A}^i_{n}|^2\right)^{\alpha/2}
\leq C\left(\sum_{n=0}^{\infty}\rho^{2n}\left(\mathbb{E}_{\xi}|W^i_{n+1}-W^i_{n}|^{\alpha}\right)^{2/\alpha}\right)^{\alpha/2}.
\end{align*}
Substituting (\ref{eq30}) into the above inequality and using the subadditivity of \(x\mapsto x^{2/\alpha}\), we deduce that
\begin{align}\label{eq33}
\sup_{n}\mathbb{E}_{\xi}|\hat{A}^i_n|^\alpha&\leq C\left[\sum_{n=0}^{\infty}\rho^{2n}\left(\sum_{r=1}^d(\lambda_{0, n-1} U_{0,\infty}(i))^{-\alpha/2}\mathbb{E}_{\xi}(W_n^i)^{\alpha/2}
\mathbb{E}_{\xi}|W_{1,n}^r-1|^\alpha\right)^{2/\alpha}\right]^{\alpha/2}\nonumber\\
&\leq C\sup_{n}\mathbb{E}_{\xi}(W_n^i)^{\alpha/2}\left[\sum_{r=1}^d\sum_{n=0}^{\infty}\rho^{2n}(\lambda_{0, n-1} U_{0,\infty}(i))^{-1}\left(\mathbb{E}_{\xi}|W_{1,n}^r-1|^\alpha\right)^{2/\alpha}\right]^{\alpha/2}.
\end{align}
By Theorem \ref{Thm1}, the assumption $\mathbb{E}\log\mathbb{E}_{\xi}(W^i_1)^\alpha<\infty$ means that  $\sup_{n}\mathbb{E}_{\xi}(W_n^i)^{\alpha/2}<\infty$ a.s. Furthermore,
$
\mathbb E\log^+
\left(
\mathbb E_\xi|W_{1,0}^r-1|^\alpha
\right)^{2/\alpha}<\infty.
$
As in the proof of Lemma \ref{lem10}, stationarity and ergodicity yield
\[
\lim_{n\to\infty}
\frac1n\log^+
\left(
\mathbb E_\xi|W_{1,n}^r-1|^\alpha
\right)^{2/\alpha}=0
\quad\text{a.s.}
\]
On the other hand, Lemma \ref{lem5}$(i)$ gives
\[
\lim_{n\to\infty}\frac1n
\log(\lambda_{0,n-1}U_{0,\infty}(i))
=\gamma
\quad\text{a.s.}
\]
Consequently,
\begin{align*}
\limsup_{n\rightarrow\infty}\frac{1}{n}&\log\left[\rho^{2n}(\lambda_{0, n-1} U_{0,\infty}(i))^{-1}
\max\{(\mathbb{E}_{\xi}|W_{1,n}^r-1|^\alpha)^{2/\alpha},1\}\right]
=2\log\rho-\gamma \ \ \mathrm{a.s}.
\end{align*}
The root test therefore implies
$$\sum_{n=0}^{\infty}\rho^{2n}(\lambda_{0, n-1} U_{0,\infty}(i))^{-1}\left(\mathbb{E}_{\xi}|W_{1,n}^r-1|^\alpha\right)^{2/\alpha}<\infty \ \ \text{a.s.} \ \ \forall1\leq i,r\leq d.$$
Combining this with (\ref{eq33}), we obtain $\sup_{n}\mathbb{E}_{\xi}|\hat{A}^i_n|^\alpha<\infty$ for all $1\leq i\leq d.$ This proves the sufficient condition.

We now turn to the converse. Assume that condition $(\mathbf{A})$ holds and that (\ref{EQ13}) is satisfied. Since \(\alpha/2>1\),
\begin{align*}
\left(\sum_{n=0}^{\infty}\rho^{2n}|W^i_{n+1}-W^i_{n}|^2\right)^{\alpha/2}
\geq\sum_{n=0}^{\infty}\rho^{n\alpha}|W^i_{n+1}-W^i_{n}|^\alpha.
\end{align*}
Combining this with the lower bound in Burkholder's inequality and the increment estimate (\ref{EQ56}), we obtain
\begin{align*}
\sup_{n}\mathbb{E}_{\xi}|\hat{A}^i_n|^\alpha
&\geq c_\alpha\mathbb{E}_{\xi}\left(\sum_{n=0}^{\infty}\rho^{2n}|W^i_{n+1}-W^i_{n}|^2\right)^{\alpha/2}\\
&\geq c_\alpha\sum_{n=0}^{\infty}\rho^{n\alpha}\mathbb{E}_{\xi}|W^i_{n+1}-W^i_{n}|^\alpha\\
&\geq \frac{c_\alpha^2}{d^{\alpha+1}D^{2\alpha}}\sum_{r=1}^d\sum_{n=0}^{\infty}\rho^{n\alpha}M_{0,n-1}(i,r)^{\frac{\alpha}{\beta}-\alpha}\left(\mathbb{E}_{\xi}|W_{1, n}^r-1|^\beta\right)^{\frac{\alpha}{\beta}}.
\end{align*}
Since the left-hand side is finite a.s., it follows that, for all \(1\leq i,r\leq d\),
\begin{align*}
\sum_{n=0}^{\infty}\rho^{n\alpha}M_{0,n-1}(i,r)^{\frac{\alpha}{\beta}-\alpha}\left(\mathbb{E}_{\xi}|W_{1, n}^r-1|^\beta\right)^{\frac{\alpha}{\beta}}<\infty \ \ \text{a.s.}
\end{align*}
Hence,
\begin{equation*}
\limsup _{n \rightarrow \infty}\frac{1}{n}\log\left[\rho^{n\alpha}M_{0,n-1}(i,r)^{\frac{\alpha}{\beta}-\alpha}\left(\mathbb{E}_{\xi}|W_{1, n}^r-1|^\beta\right)^{\frac{\alpha}{\beta}}\right] \leq 0 \quad \text { a.s. }
\end{equation*}
Set
$$s=\alpha-\frac{\alpha}{\beta}>0.$$
By Lemma \ref{lem5}$(ii),$ we have
$$
-\frac{s}{n} \log M_{0,n-1}(i,r) \longrightarrow -s \gamma \quad \text { a.s. }
$$
Moreover,
\begin{align*}
\lim_{n\rightarrow\infty}\frac{\log\mathbb{E}_{\xi}|W_{1, n}^r-1|^\beta}{n}
&=\lim_{n\rightarrow\infty}\frac{1}{n} \sum_{k=0}^n \log \mathbb{E}_{\xi}|W_{1, k}^r-1|^\beta-\lim_{n\rightarrow\infty}\frac{1}{n} \sum_{k=0}^{n-1} \log \mathbb{E}_{\xi}|W_{1, k}^r-1|^\beta\\
&=0 \ \mathrm{a.s}.
\end{align*}
Combining these limits, we obtain
$
\alpha\log\rho+
\left(\frac{\alpha}{\beta}-\alpha\right)\gamma
\leq0.
$
Therefore, $\rho\leq\exp\{(1-1/\beta)\gamma\}.$ This completes the proof of Lemma \ref{lem11}.
\end{proof}
\begin{proof}[Proof of Theorem \ref{thm3}]
We first prove the sufficient conditions.
For \(1<\alpha\leq2\), Lemma \ref{lem10} yields
$\sup_{n\geq0}\mathbb E_\xi|\hat A_n^i|^\alpha<\infty \ \text{a.s.}$ for all \(1\leq i\leq d\). Since \((\hat A_n^i)\) is a martingale under \(\mathbb P_\xi\), it converges in quenched \(L^\alpha\). Lemma \ref{newlem3} then implies the convergence of \(A^i(\rho)\) in quenched \(L^\alpha\), and hence (\ref{EQ1}) holds. For \(\alpha>2\), the same conclusion follows from Lemma \ref{lem11}.
Finally, the necessary restrictions on \(\rho\) follow directly from the converse parts of Lemmas \ref{lem10} and \ref{lem11}. This completes the proof.
\end{proof}
\section{Proof of Theorem \ref{thm4}}\label{sec:proof-critical}
Our aim is to show that \(e^{\gamma/2}\) is the optimal rate of convergence under conditions (\ref{EQ21}) and (\ref{EQ22}). To this end, we need to apply Theorem \ref{thm3}. A key step is to use a zero-one law to derive the assertion in (\ref{12.2eq1}) from the necessary condition in Theorem \ref{thm3}. We divide the proof into three steps.

In Step 1, we verify that the moment conditions required in Theorem \ref{thm3} are satisfied for \(\beta=2\). In Step 2, we derive upper and lower bounds relating the martingale tails in the original environment to those in the shifted environment. For the lower bound, we single out one first generation particle of a fixed type and introduce an auxiliary \(\sigma\)-field. By conditioning on this \(\sigma\)-field, the remaining centered contributions have conditional expectation zero, allowing us to isolate the contribution of the selected particle. We then apply conditional Jensen's inequality to obtain the desired lower estimate. These estimates will be used to establish the zero-one law in Step 3. More precisely, we show that the event of simultaneous convergence for all initial types is invariant under the environment shift. Finally, the ergodicity of the shift operator yields the desired zero-one law.

\begin{proof}[Proof of Theorem \ref{thm4}]

$\mathbf{Step 1.}$ We first verify the logarithmic moment conditions required by Theorem \ref{thm3}. For any random variable $X$ and $1 \leq q_1 \leq q_2$, the monotonicity of conditional $L^q$-norms gives
$
\left(\mathbb{E}_\xi |X|^{q_1}\right)^{1/q_1} \leq \left(\mathbb{E}_\xi |X|^{q_2}\right)^{1/q_2}.
$
We have ,
\begin{equation*}
\frac{1}{q_1}\log^+ \mathbb{E}_\xi |X|^{q_1} \leq \frac{1}{q_2}\log^+ \mathbb{E}_\xi |X|^{q_2},
\end{equation*}
and
\begin{equation*}
\frac{1}{q_2}\log^- \mathbb{E}_\xi |X|^{q_2} \leq \frac{1}{q_1}\log^- \mathbb{E}_\xi |X|^{q_1}.
\end{equation*}
Thus condition (\ref{EQ22}) ensures that $\mathbb{E}\log^+ \mathbb{E}_\xi |W^i_{1} - 1|^\alpha < \infty$ and $\mathbb{E}\log^+ \mathbb{E}_\xi |W^i_{1} - 1|^2 < \infty.$ If $\rho<e^{\gamma/2}$, applying Theorem \ref{thm3}$(i)$ with $\beta=2$ when $\alpha\in(1,2]$, and Theorem \ref{thm3}$(ii)$ when $\alpha>2$, we get (\ref{EQ1}) holds.

Condition (\ref{EQ21}) ensures that
$\mathbb{E}\log^- \mathbb{E}_\xi |W^i_{1} - 1|^\alpha < \infty$ and $\mathbb{E}\log^- \mathbb{E}_\xi |W^i_{1} - 1|^2 < \infty.$ Together with condition (\ref{EQ22}), we obtain  $\mathbb{E}|\log \mathbb{E}_\xi |W^i_{1} -1|^\alpha| < \infty$ and $\mathbb{E}|\log \mathbb{E}_\xi |W^i_{1} -1|^2| < \infty.$ Applying Theorem \ref{thm3}$(i)$ when $\alpha\in(1,2]$ and Theorem \ref{thm3}$(ii)$ with $\beta=2$ when $\alpha>2$, we conclude that (\ref{EQ1}) implies  $\rho\leq e^{\gamma/2}.$

$\mathbf{Step 2.}$ To prove the zero-one law for the convergence in (\ref{EQ1}), we compare the
martingale tail in the original environment with the tails in the shifted environment. The following equation is the first-generation decomposition of the fundamental martingale:
\begin{align}\label{EQ16}
W_{n+1}^i=\sum_{r=1}^d \frac{U_{1, \infty}(r)}{\lambda_0 U_{0, \infty}(i)} \sum_{l=1}^{Z_1^i(r)} W_{l, 1, n}^r
\end{align}
where
$$
W_{l, 1, n}^r:=\frac{\left\langle Z_{l, 1, n}^r, U_{n+1, \infty}\right\rangle}{\lambda_{1, n} U_{1, \infty}(r)}.
$$
Here $(Z_{l, 1, n}^r=(Z_{l, 1, n}^r(1),\cdots,Z_{l, 1, n}^r(d)))_{n \geq 0}$ is a supercritical MBPRE in the shifted environment $T \xi$. The random
variable $Z_{l, 1, n}^r(j)$ represents the offspring of type $j$ at time $n+1$ of the $l$-th particle of type $r$ in the first generation. The quantities $U_{n+1,\infty}$ and $\lambda_{1,n}U_{1,\infty}(r)$ are the shifted versions of $U_{n,\infty}, \lambda_{0,n}U_{0,\infty}(r)$ under $T\xi$. Given $\xi$, the random variables $(W_{l,1,n}^r)_{l \geq 1}$ are i.i.d., independent of $Z_1^i$, and have common quenched distribution
$$\mathbb{P}_{\xi}(W_{l, 1, n}^r \in \cdot)=\mathbb{P}_{T \xi}\left(W_{n}^r \in \cdot\right).$$
Let $W^r_{l,1,\infty}$ be the a.s. limit of $W^r_{l,1,n}$. Passing to the limit as $n\rightarrow\infty$ in (\ref{EQ16}), we get, for all $1\leq i\leq d,$
\begin{equation*}
W^i=\sum_{r=1}^d \frac{U_{1, \infty}(r)}{\lambda_0 U_{0, \infty}(i)} \sum_{l=1}^{Z_1^i(r)} W^r_{l,1,\infty}.
\end{equation*}
Conditional on $\xi$, the random variables $(W^r_{l,1,\infty})_{l \geq 1}$ are i.i.d. and independent of $Z_1^i$, with common distribution $\mathbb{P}_{\xi}(W^r_{l,1,\infty} \in \cdot)=\mathbb{P}_{T \xi}\left(W^r \in \cdot\right)$.
Hence, we obtain the following decomposition of the martingale tail:
\begin{equation}\label{EQ17}
W^i-W_n^i=\sum_{r=1}^d \frac{U_{1, \infty}(r)}{\lambda_0 U_{0, \infty}(i)} \sum_{l=1}^{Z_1^i(r)}(W^r_{l,1,\infty}-W_{l, 1, n-1}^r).
\end{equation}
We first derive an upper bound. Applying the inequality \eqref{9.25eq1},
\begin{align*}
\mathbb{E}_{\xi}\left[\left(\sum_{l=1}^{Z_1^i(r)}|W^r_{l,1,\infty}-W_{l, 1, n-1}^r|\right)^\alpha|Z_1^i(r)\right]
&\leq Z_1^i(r)^{\alpha-1}\sum_{l=1}^{Z_1^i(r)}\left(\mathbb{E}_{\xi}|W^r_{l,1,\infty}-W_{l, 1, n-1}^r|^\alpha|Z_1^i(r)\right)\\
&= Z_1^i(r)^{\alpha}\mathbb{E}_{T\xi}|W^r-W_{n-1}^r|^\alpha.
\end{align*}
Taking conditional expectations on both sides,
\begin{align*}
\mathbb{E}_{\xi}\left(\sum_{l=1}^{Z_1^i(r)}|W^r_{l,1,\infty}-W_{l, 1, n-1}^r|\right)^\alpha
\leq \mathbb{E}_{\xi}Z_1^i(r)^{\alpha}\mathbb{E}_{T\xi}|W^r-W_{n-1}^r|^\alpha.
\end{align*}
and hence
\begin{align}\label{EQ19}
\mathbb{E}_{\xi}|W^i-W_n^i|^\alpha
&\leq \mathbb{E}_{\xi}\left(\sum_{r=1}^d\frac{U_{1, \infty}(r)}{\lambda_0 U_{0, \infty}(i)} \sum_{l=1}^{Z_1^i(r)}|W^r_{l,1,\infty}-W_{l, 1, n-1}^r|\right)^\alpha\nonumber\\
&\leq \mathbb{E}_{\xi}\left(W_1^i \max_{1\leq r\leq d}\sum_{l=1}^{Z_1^i(r)}\frac{|W^r_{l,1,\infty}-W_{l, 1, n-1}^r|}{Z_1^i(r)}\right)^\alpha\nonumber\\
&\leq \sum_{r=1}^d\mathbb{E}_{\xi}\left(W_1^i\right)^\alpha\mathbb{E}_{T\xi}|W^r-W_{n-1}^r|^\alpha.
\end{align}

For the lower bound, it suffices to retain one descendant of a fixed type. In the sum $\sum_{l=1}^{Z_1^i(r)}(W^r_{l,1,\infty}-W_{l, 1, n-1}^r)$ for type $r$ in (\ref{EQ17}), separate the term $l=1:$
\begin{align*}
\sum_{l=1}^{Z_1^i(r)}(W^r_{l,1,\infty}-W_{l, 1, n-1}^r)=(W^r_{1,1,\infty}-W_{1, 1, n-1}^r)\mathbf{1}_{\left\{Z_1^i(r) \geq 1\right\}}+\sum_{l=2}^{Z_1^i(r)}(W^r_{l,1,\infty}-W_{l, 1, n-1}^r)
\end{align*}
with the convention that $\sum_{l=2}^{Z_1^i(r)}(W^r_{l,1,\infty}-W_{l, 1, n-1}^r)=0$ when $Z_1^i(r)\leq1$. Isolating the resulting contribution of type $r$ in (\ref{EQ17}) gives
\begin{align*}
W^i-W_n^i&=\frac{U_{1, \infty}(r)}{\lambda_0 U_{0, \infty}(i)}\sum_{l=1}^{Z_1^i(r)}(W^r_{l,1,\infty}-W_{l, 1, n-1}^r)+\sum_{\substack{1 \leq s \leq d
\\
s \neq r}} \frac{U_{1, \infty}(s)}{\lambda_0 U_{0, \infty}(i)} \sum_{l=1}^{Z_1^i(s)}(W^s_{l,1,\infty}-W_{l, 1, n-1}^s)\\
&=\frac{U_{1, \infty}(r)}{\lambda_0 U_{0, \infty}(i)}(W^r_{1,1,\infty}-W_{1, 1, n-1}^r)\mathbf{1}_{\left\{Z_1^i(r) \geq 1\right\}}
+R_{n,r}^i,
\end{align*}
where
\begin{align*}
R_{n,r}^i=\frac{U_{1, \infty}(r)}{\lambda_0 U_{0, \infty}(i)}\sum_{l=2}^{Z_1^i(r)}(W^r_{l,1,\infty}-W_{l, 1, n-1}^r)+\sum_{\substack{1 \leq s \leq d \\ s \neq r}} \frac{U_{1, \infty}(s)}{\lambda_0 U_{0, \infty}(i)} \sum_{l=1}^{Z_1^i(s)}(W^s_{l,1,\infty}-W_{l, 1, n-1}^s)
\end{align*}
collects the contributions from all particles of types other than $r$, together with those from the remaining particles of type $r$. We next introduce an auxiliary $\sigma$-field to eliminate these remaining centered contributions by conditional expectation. Fix $r$ and set
$$\mathcal{T}_{n}^{i,r}=\sigma\left\{\xi,Z_1^i(1), \cdots, Z_1^i(d), W^r_{1,1,\infty}-W_{1,1,n-1}^r\right\}.$$
Given $\xi$, the random variables $(W^r_{l,1,\infty}-W_{l, 1, n-1}^r)_{l \geq 1}$ are i.i.d. and independent of $Z_1^i$. Hence
\begin{align*}
\mathbb{E}_{\xi}\left(\frac{U_{1, \infty}(r)}{\lambda_0 U_{0, \infty}(i)}\sum_{l=2}^{Z_1^i(r)}(W^r_{l,1,\infty}-W_{l, 1, n-1}^r)|\mathcal{T}_{n}^{i,r}\right)
=\frac{U_{1, \infty}(r)}{\lambda_0 U_{0, \infty}(i)}\sum_{l=2}^{Z_1^i(r)}\mathbb{E}_{T\xi}\left(W^r-W_{n-1}^r\right)=0,
\end{align*}
and likewise the sum over \(s\ne r\) has conditional expectation zero. Thus
\begin{align*}
\mathbb{E}_{\xi}(W^i-W_n^i|\mathcal{T}_{n}^{i,r})
=\frac{U_{1, \infty}(r)}{\lambda_0 U_{0, \infty}(i)}(W^r_{1,1,\infty}-W_{1, 1, n-1}^r)\mathbf{1}_{\left\{Z_1^i(r) \geq 1\right\}}.
\end{align*}
Using the convexity $x\mapsto|x|^\alpha$, by Jensen's inequality,
\begin{align*}
\mathbb{E}_{\xi}(|W^i-W_n^i|^\alpha|\mathcal{T}_{n}^{i,r})\geq\left(\frac{U_{1, \infty}(r)}{\lambda_0 U_{0, \infty}(i)}\right)^\alpha|W^r_{1,1,\infty}-W_{1, 1, n-1}^r|^\alpha\mathbf{1}_{\left\{Z_1^i(r) \geq 1\right\}}.
\end{align*}
Taking conditional expectations and using independence of $(W^r_{1,1,\infty}-W_{1, 1, n-1}^r)$ and $Z_1^i$ under $\mathbb{P}_\xi,$ we obtain the lower bound
\begin{align}\label{EQ18}
\mathbb{E}_{\xi}|W^i-W_n^i|^\alpha&\geq\left(\frac{U_{1, \infty}(r)}{\lambda_0 U_{0, \infty}(i)}\right)^\alpha\mathbb{E}_{\xi}\left(|W^r_{1,1,\infty}-W_{1, 1, n-1}^r|^\alpha\mathbf{1}_{\left\{Z_1^i(r) \geq 1\right\}}\right)\nonumber\\
&=\left(\frac{U_{1, \infty}(r)}{\lambda_0 U_{0, \infty}(i)}\right)^\alpha\mathbb{E}_{T\xi}|W^r-W_{n-1}^r|^\alpha\mathbb{P}_{\xi}\left(Z_1^i(r) \geq 1\right).
\end{align}
The coefficient in this lower bound is strictly positive. In fact, the condition $(\mathbf{A})$ gives $M_{0}(i,j)>0$ a.s. for every $1\leq i,j\leq d.$ Since $Z_1^i(r)$ is non-negative and integer-valued, it follows that $\mathbb{P}_{\xi}\left(Z_1^i(r) \geq 1\right)>0$ a.s.

$\mathbf{Step 3.}$  We establish the zero-one law and the converse rate.
Define
$$D=\left\{\xi: \lim _{n \rightarrow \infty} \rho^n\left(\mathbb{E}_{\xi}\left|W^i-W_n^i\right|^\alpha\right)^{1 / \alpha}=0, \  1\leq i\leq d\right\}.$$
If $\xi\in D$, the positivity of the coefficient in (\ref{EQ18}) implies, for all $1\leq r\leq d,$
$$\rho^{n-1}\left(\mathbb{E}_{T \xi}\left|W^r-W_{n-1}^r\right|^\alpha\right)^{1 / \alpha} \longrightarrow 0.$$
Hence $T\xi\in D.$ Conversely, suppose that $T\xi\in D.$ For all $1\leq r\leq d,$
$$\rho^{n-1}\left(\mathbb{E}_{T \xi}\left|W^r-W_{n-1}^r\right|^\alpha\right)^{1 / \alpha} \longrightarrow 0 ,$$ by (\ref{EQ19}), we have
$$\rho^n\left(\mathbb{E}_{\xi}|W^i-W_n^i|^\alpha\right)^{1 / \alpha} \longrightarrow 0 \ \ \text{for all} \ \ 1\leq i\leq d.$$
Thus, $\xi\in D$, proving the shift invariance $D=T^{-1}D.$ Since the environment $\xi$ is i.i.d., the shift operator $T$ is ergodic. Therefore, any $T$-invariant event has probability either $0$ or $1,$ so
\begin{align}\label{EQ20}
\mathbb{P}(D)\in\{0,1\}.
\end{align}

It remains to exclude convergence above the critical rate. Let $\rho>e^{\gamma/2}$. By the zero-one law, it suffices to show $\mathbb{P}(D)=0$. If instead $\mathbb{P}(D)=1$, then, for all $1\leq i\leq d$, we have (\ref{EQ1}) holds.
For $1<\alpha\leq2$, the converse in Theorem \ref{thm3}$(i),$ together with $
\mathbb{E}\left|\log \mathbb{E}_\xi |W^r_{1} - 1|^\alpha\right| < \infty,$ implies $\rho \leq e^{\gamma/2},$ which contradicts \(\rho>e^{\gamma/2}\). For $\alpha>2$, we use the moment condition $
\mathbb{E}\left|\log \mathbb{E}_\xi |W^r_{1,0} - 1|^2\right| < \infty,
$ verified in Step 1, and apply the converse in Theorem \ref{thm3}$(ii)$ with $\beta = 2$. This again yields \(\rho \leq e^{\gamma/2}\), contradicting \(\rho>e^{\gamma/2}\). Hence $\mathbb{P}(D)=0$, and therefore
$$
\limsup _{n \rightarrow \infty} \rho^n\left(\mathbb{E}_{\xi}\left|W^i-W_n^i\right|^\alpha\right)^{1 / \alpha}>0 \quad \text { a.s. }
$$
This completes the proof.
\end{proof}
\section{Proof of Theorem \ref{thm5}}\label{sec:proof-components}
The proof combines the quenched \(L^\alpha\) convergence of the fundamental martingale with the exponential contraction of products of stochastic matrices. We decompose each normalized population component into three terms: a martingale tail, a matrix contraction error, and accumulated centered offspring fluctuations (see (\ref{10.6eq1})). These terms are controlled by Theorem \ref{thm3}, Lemma \ref{10.6lem1}, and Lemma \ref{10.1lem1}, respectively. By choosing an appropriate intermediate generation, we establish exponential convergence of the normalized components, possibly at a slower rate than that of the fundamental martingale.

We recall the following result from \cite{GLP2022}, which establishes the uniform exponential convergence of products of stochastic matrices.
\begin{lem}\label{10.6lem1}
(\cite{GLP2022}, Lemma 5.2) Assume that $\mathbf{(A)}$ holds. For \(n\geq1\) and \(1\leq i,j,r\leq d\), define
\[
\Pi_n^i(j,r)
:=
\frac{M_{0,n-1}(i,r)M_n(r,j)}
     {M_{0,n}(i,j)}.
\]
Then \(\Pi_n^i\) is a stochastic matrix. For \(n,k\geq1\), let
\[
\Pi_{n+k,n}^i
:=
\Pi_{n+k}^i\cdots\Pi_n^i.
\]
Then, for all \(1\leq i,j,r\leq d\),
\[
\Pi_{n+k,n}^i(j,r)
=
\frac{M_{0,n-1}(i,r)M_{n,n+k}(r,j)}
     {M_{0,n+k}(i,j)}.
\]
Moreover, as \(k\to\infty\),
\[
\Pi_{n+k,n}^i
\longrightarrow
\Pi_{\infty,n}^i
\qquad\mathrm{a.s.},
\]
where
\begin{equation}\label{10.5eq2}
\Pi_{\infty,n}^i(j,r)
=
\frac{M_{0,n-1}(i,r)U_{n,\infty}(r)}
     {\lambda_{0,n-1}U_{0,\infty}(i)}.
\end{equation}
Furthermore, there exist constants \(C>0\) and \(\delta\in(0,1)\) such that for all $k\geq0$, \(1\leq i\leq d\),
\[
\sup_{n\geq1}
\left\|
\Pi_{n+k,n}^i-\Pi_{\infty,n}^i
\right\|
\leq C\delta^k,
\quad \mathrm{a.s.}
\]
\end{lem}
The following lemma controls the centered offspring fluctuations arising in each generation.
\begin{lem}\label{10.1lem1}
Let $\alpha>1$ and $\rho>1$. Assume that $\mathbf{(A)}$ and (\ref{eq27}) hold. For $n\geq1$ and $1\leq i,j,r\leq d,$ define
$$\Delta_n^i(j,r):=\sum_{l=1}^{Z_{n-1}^i(j)}\left[N_{l,n-1}^j(r)-M_{n-1}(j,r)\right].$$
Suppose that either of the following conditions is satisfied:
\begin{enumerate}[label=(\roman*),leftmargin=2.8em,itemsep=5pt]
\item $1<\alpha\leq2$, and, for some $\beta\in[\alpha,2]$,
\[
\mathbb{E}\log\mathbb{E}_{\xi}(W_1^i)^\beta<\infty
\quad\text{for all }1\leq i\leq d,
\qquad
\rho<\exp\left\{\left(1-\frac1\beta\right)\gamma\right\};
\]
\item $\alpha>2$, and
\[
\mathbb{E}\log\mathbb{E}_{\xi}(W_1^i)^\alpha<\infty
\quad\text{for all }1\leq i\leq d,
\qquad
\rho<\exp\left\{\frac{\gamma}{2}\right\}.
\]
\end{enumerate}
Then, for all $1\leq i,r\leq d$,
\begin{equation}\label{EQ27}
\lim_{n\to\infty}\frac{\rho^n}{M_{0,n-1}(i,r)}
\left[
\mathbb{E}_{\xi}
\left|
\sum_{j=1}^d\Delta_n^i(j,r)
\right|^\alpha
\right]^{1/\alpha}
=0
\qquad\mathrm{a.s.}
\end{equation}
\end{lem}
\begin{proof}
$(i)$ For $1<\alpha\leq2$, choose $\beta\in[\alpha,2].$ Given ${\xi}$, for each $1\leq j,r\leq d$ the random variables $\{N_{l, n-1}^j(r)-M_{n-1}(j, r):l\geq1\}$ are i.i.d. and centered, and independent of $Z_{n-1}^i$. Applying $\left|x_1+\cdots+x_d\right|^\beta \leq d^{\beta-1} \sum_{s=1}^d\left|x_s\right|^\beta$ and Lemma \ref{lem4}, we obtain, for every $1\leq i,r\leq d,$
\begin{align}\label{EQ64}
\mathbb{E}_{\xi}\left[\left|\sum_{j=1}^d\Delta_n^i(j,r)\right|^\beta \mid \mathcal{F}_{n-1}\right]&\leq d^{\beta-1}\mathbb{E}_{\xi}\left[\sum_{j=1}^d \left|\Delta_n^i(j,r)\right|^\beta \mid \mathcal{F}_{n-1}\right] \nonumber\\
&\leq d^{\beta-1} B_\beta^\beta \sum_{j=1}^d Z_{n-1}^i(j) \mathbb{E}_{\xi}\left|N_{l, n-1}^j(r)-M_{n-1}(j, r)\right|^\beta.
\end{align}
The mean matrix product identity gives, for each $1\leq i,r\leq d,$ $M_{0, n-1}(i, r)=\sum_{j=1}^d M_{0, n-2}(i, j) M_{n-1}(j, r),$
and hence
\[
0<
\frac{M_{0,n-2}(i,j)M_{n-1}(j,r)}
     {M_{0,n-1}(i,r)}
\leq1,
\]
so that
$$
\frac{M_{0, n-2}(i, j) M_{n-1}(j, r)^\beta}{M_{0, n-1}(i, r)^\beta} \\
\leq M_{0, n-2}(i, j)^{1-\beta}.
$$
Taking conditional expectations on both sides of (\ref{EQ64}), dividing by $M_{0, n-1}(i, r)^\beta$, and using the fact that \(\mathbb{E}_{\xi} Z_{n-1}^{i}(j) = M_{0,\,n-2}(i,j)\), we have
\begin{align}\label{EQ65}
\mathbb{E}_{\xi}\left|\sum_{j=1}^d\frac{\Delta_n^i(j,r)}{M_{0, n-1}(i, r)}\right|^\beta
&\leq d^{\beta-1} B_\beta^\beta \sum_{j=1}^d \frac{M_{0, n-2}(i, j) M_{n-1}(j, r)^\beta}{M_{0, n-1}(i, r)^\beta} \mathbb{E}_{\xi}\left|\frac{N_{1, n-1}^j(r)}{M_{n-1}(j, r)}-1\right|^\beta \nonumber\\
&\leq d^{\beta-1} B_\beta^\beta \sum_{j=1}^d M_{0, n-2}(i, j)^{1-\beta}\mathbb{E}_{\xi}\left|\frac{N_{1, n-1}^j(r)}{M_{n-1}(j, r)}-1\right|^\beta.
\end{align}
To verify logarithmic integrability of the centered offspring moments, use Theorem \ref{Thm1}, which makes $\mathbb{E} \log \mathbb{E}_{\xi}(W_1^i)^\beta<\infty$ equivalent to $\mathbb{E} \log \mathbb{E}_{\xi}(\frac{Z_1^i(j)}{M_0(i,j)})^\beta<\infty$; moreover $$\left|\frac{Z_1^i(j)}{M_0(i, j)}-1\right|^\beta \leq 2^{\beta-1}\left[\left(\frac{Z_1^i(j)}{M_0(i, j)}\right)^\beta+1\right],$$
then
$$
\mathbb{E} \log ^{+} \mathbb{E}_{\xi}\left|\frac{Z_1^i(j)}{M_0(i, j)}-1\right|^\beta<\infty.
$$
Consequently,
\begin{align}\label{10.leq2}
\lim _{n \rightarrow \infty} \frac{1}{n} \log ^{+} \mathbb{E}_{\xi}\left|\frac{Z_1^i(j)}{M_0(i, j)}-1\right|^\beta=0 \quad \text {a.s.} \quad \forall 1\leq i,j\leq d.
\end{align}
Together with Lemma \ref{lem5}$(ii)$, this yields
\begin{align}\label{EQ59}
\limsup _{n \rightarrow \infty} &\frac{1}{n} \log \left[\rho^{\beta n} M_{0, n-2}(i, j)^{1-\beta} \mathbb{E}_{\xi}\left|\frac{N_{1, n-1}^j(r)}{M_{n-1}(j, r)}-1\right|^\beta\right]\nonumber\\
& \ \ \ \ \ \ \ \ \ \ \ \ \ \ \ \ \ \ \ \ \leq\beta \log \rho+(1-\beta) \gamma<0 \ \ \mathrm{a.s.}
\end{align}
The root test therefore gives
\begin{align*}
\sum_{n=2}^{\infty}\sum_{j=1}^d\rho^{\beta n}M_{0, n-2}(i, j)^{1-\beta}\mathbb{E}_{\xi}\left|\frac{N_{1, n-1}^j(r)}{M_{n-1}(j, r)}-1\right|^\beta<\infty \ \ \mathrm{a.s.}
\end{align*}
Substitution into (\ref{EQ65}) gives
\begin{align*}
\sum_{n=2}^{\infty} \rho^{\beta n}&\mathbb{E}_{\xi}\left|\sum_{j=1}^d\frac{\Delta_n^i(j,r)}{M_{0, n-1}(i, r)}\right|^\beta<\infty \ \ \mathrm{a.s.}
\end{align*}
Hence
$$
\begin{aligned}
& \lim _{n \rightarrow \infty} \rho^n\left[\mathbb{E}_{\xi}\left|\frac{\Delta_n^i(j,r)}{M_{0, n-1}(i, r)}\right|^\beta\right]^{1 / \beta}=0 \ \ \mathrm{a.s.}
\end{aligned}
$$
Finally, monotonicity of conditional moments gives $(\mathbb{E}_{\xi}|X|^\alpha)^{1 / \alpha} \leq(\mathbb{E}_{\xi}|X|^\beta)^{1 / \beta}$ for $\alpha\leq \beta$. So (\ref{EQ27}) holds.

$(ii)$ For $\alpha>2,$ by Lemma \ref{lem4},
\begin{align}\label{EQ24}
\mathbb{E}_{\xi}&\left[\left|\sum_{j=1}^d\Delta_n^i(j,r)\right|^\alpha \mid \mathcal{F}_{n-1}\right]\leq d^{\alpha-1} B_\alpha^\alpha \sum_{j=1}^d\left(Z_{n-1}^i(j)\right)^{\alpha / 2} \mathbb{E}_{\xi}\left|N_{1, n-1}^j(r)-M_{n-1}(j, r)\right|^\alpha.
\end{align}
By (\ref{9.26eq1}) and Theorem \ref{Thm1},
\begin{align}\label{EQ25}
\mathbb{E}_{\xi}\left(Z_{n-1}^i(j)\right)^{\alpha / 2} 
\leq\left(d D^2\right)^{\alpha / 2} M_{0, n-2}(i, j)^{\alpha / 2}\sup _{n \geq 0}\mathbb{E}_{\xi}\left(W_{n}^i\right)^{\alpha / 2}.
\end{align}
Taking quenched expectations on both sides of (\ref{EQ24}), using (\ref{EQ25}), we deduce
\begin{align*}
&\mathbb{E}_{\xi}\left|\sum_{j=1}^d\frac{\Delta_n^i(j,r)}{M_{0, n-1}(i, r)}\right|^\alpha \\
&\leq \left(d D^2\right)^{\alpha / 2}d^{\alpha-1} B_\alpha^\alpha\sup _{n \geq 0} \mathbb{E}_{\xi}\left(W_n^i\right)^{\alpha / 2} \sum_{j=1}^d \frac{M_{0, n-2}(i, j)^{\alpha / 2} M_{n-1}(j, r)^\alpha}{M_{0, n-1}(i, r)^\alpha} \mathbb{E}_{\xi}\left|\frac{N_{1, n-1}^j(r)}{M_{n-1}(j, r)}-1\right|^\alpha .
\end{align*}
The matrix factors satisfy
$$
\frac{M_{0, n-2}(i, j)^{\alpha / 2} M_{n-1}(j, r)^\alpha}{M_{0, n-1}(i, r)^\alpha}
\leq M_{0, n-2}(i, j)^{-\alpha / 2}.
$$
Substituting this comparison yields
\begin{align}\label{EQ60}
\mathbb{E}_{\xi}\left|\sum_{j=1}^d\frac{\Delta_n^i(j,r)}{M_{0, n-1}(i, r)}\right|^\alpha \leq C^i(\xi)\sum_{j=1}^d M_{0, n-2}(i, j)^{-\alpha / 2}\mathbb{E}_{\xi}\left|\frac{N_{1, n-1}^j(r)}{M_{n-1}(j, r)}-1\right|^\alpha ,
\end{align}
where $C^i(\xi)=\left(d D^2\right)^{\alpha / 2}d^{\alpha-1} B_\alpha^\alpha\sup _{n \geq 0} \mathbb{E}_{\xi}\left(W_n^i\right)^{\alpha / 2}<\infty$ a.s. The argument for (\ref{10.leq2}) applies at exponent $\alpha$. Hence the logarithmic
growth rate of each summand in (\ref{EQ60}), after multiplication by $\rho^{n\alpha}$, is at most $\alpha\log\rho-\alpha/2\gamma<0.$ Indeed,
$$
\begin{aligned}
\limsup _{n \rightarrow \infty} \frac{1}{n} \log \left[\rho^{\alpha n} M_{0, n-2}(i, j)^{-\alpha / 2} \mathbb{E}_{\xi}\left|\frac{N_{1, n-1}^j(r)}{M_{n-1}(j, r)}-1\right|^\alpha\right]\leq\alpha \log \rho-\frac{\alpha}{2} \gamma<0 \ \  \mathrm{a.s.}
\end{aligned}
$$
The root test therefore gives
$$
\sum_{n=2}^{\infty} \rho^{\alpha n} \mathbb{E}_{\xi}\left|\sum_{j=1}^d\frac{\Delta_n^i(j,r)}{M_{0, n-1}(i, r)}\right|^\alpha<\infty \ \ \mathrm{a.s.},
$$
and hence (\ref{EQ27}) holds.
\end{proof}

\begin{proof}[Proof of Theorem \ref{thm5}]
From (\ref{eq11}), for each $1\leq i,r\leq d$,
\[Z_m^i(r)=\sum_{s=1}^dZ_{m-1}^i(s)M_{m-1}(s,r)+\sum_{s=1}^d\Delta_m^i(s,r).\]
Dividing by \(M_{0,m-1}(i,r)\), we obtain
\begin{align}\label{10.05eq1}
\frac{Z_m^i(r)}{M_{0,m-1}(i,r)}={}&\sum_{s=1}^d\Pi_{m-1}^i(r,s)\frac{Z_{m-1}^i(s)}{M_{0,m-2}(i,s)}+\sum_{s=1}^d\frac{\Delta_m^i(s,r)}{M_{0,m-1}(i,r)}.
\end{align}
Iterating \eqref{10.05eq1}, for \(1\leq m<n\), we have
\begin{align}\label{10.5eq4}
\frac{Z_n^i(j)}
     {M_{0,n-1}(i,j)}={}&\sum_{r=1}^d\Pi_{n-1,m}^i(j,r)\frac{Z_m^i(r)}
     {M_{0,m-1}(i,r)}+\sum_{l=m+1}^{n}\sum_{r=1}^d\Pi_{n-1,l}^i(j,r)\frac{\sum_{s=1}^d\Delta_l^i(s,r)}{M_{0,l-1}(i,r)},
\end{align}
where, when \(l=n\), the matrix \(\Pi_{n-1,n}^i\) is understood to be the identity matrix.

On the other hand, by (\ref{10.1eq1}) and (\ref{10.5eq2}),
\begin{align}\label{10.5eq3}
W_m^i
&=
\sum_{r=1}^d
\Pi_{\infty,m}^i(j,r)
\frac{Z_m^i(r)}
     {M_{0,m-1}(i,r)}.
\end{align}
Subtracting \(W^i\) from (\ref{10.5eq4}) and using (\ref{10.5eq3}), we obtain the following decomposition of the tail of the normalized population component:
\begin{align}\label{10.6eq1}
\frac{Z_n^i(j)}{M_{0,n-1}(i,j)}-W^i
&=W_m^i-W^i+
\sum_{r=1}^d\left[
\Pi_{n-1,m}^i(j,r)-
\Pi_{\infty,m}^i(j,r)\right]
\frac{Z_m^i(r)}{M_{0,m-1}(i,r)}\nonumber\\
& \ \ \ \ \ \ \ \ \ \ \ \ \ \ \ \ \ \ \ \ \ +
\sum_{l=m+1}^{n}
\sum_{r=1}^d\Pi_{n-1,l}^i(j,r)
\frac{\sum_{s=1}^d\Delta_l^i(s,r)}{M_{0,l-1}(i,r)}\nonumber\\
&=:I^i_1(m)+I^{i,j}_2(m,n)+I^{i,j}_3(m,n).
\end{align}
We estimate the three terms on the right-hand side separately. By Theorem \ref{thm3},
\begin{align}\label{10.6eq2}
\left(\mathbb E_\xi|W_m^i-W^i|^\alpha\right)^{1/\alpha}=o(\rho^{-m})\quad\mathrm{a.s.}\end{align}
For the second term, Lemma \ref{10.6lem1} gives
$
\left\|
\Pi_{n-1,m}^i-\Pi_{\infty,m}^i
\right\|
\leq C\delta^{\,n-m}.
$
Hence, by equivalence of norms,
\[\left|\Pi_{n-1,m}^i(j, r)-\Pi_{\infty,m}^i(j ,r)\right|\leq C\delta^{\,n-m}, \ \ 1\leq r\leq d.\]
Therefore, by \eqref{9.26eq1},
\[\begin{aligned}
\left|I^{i,j}_2(m,n)\right|\leq C\delta^{n-m}W_m^i.
\end{aligned}\]
By Theorem \ref{Thm1},
$
\sup_{m\geq0}
\mathbb E_\xi(W_m^i)^\alpha
<\infty \ \mathrm{a.s.}
$
Consequently, for some finite random variable \(C_i(\xi)\),
\begin{align}\label{10.6eq3}
\left(\mathbb E_\xi|I^{i,j}_2(m,n)|^\alpha\right)^{1/\alpha}\leq C_i(\xi)\delta^{\,n-m}.
\end{align}
It remains to estimate the last term in \eqref{10.6eq1}. By Minkowski's inequality,
\begin{align*}
\left(\mathbb E_\xi|I^{i,j}_3(m,n)|^\alpha\right)^{1/\alpha}
&\leq\sum_{l=m+1}^{n}\sum_{r=1}^d\Pi_{n-1,l}^i(j,r)\left[\mathbb E_\xi\left|\frac{\sum_{s=1}^d\Delta_l^i(s,r)}{
M_{0,l-1}(i,r)}\right|^\alpha\right]^{1/\alpha}\nonumber\\
&\leq\sum_{l=m+1}^{n}\sum_{r=1}^d\left[\mathbb E_\xi\left|\frac{\sum_{s=1}^d\Delta_l^i(s,r)}{
M_{0,l-1}(i,r)}\right|^\alpha\right]^{1/\alpha}.
\end{align*}
For $1<\rho<\exp\{\gamma/2\}.$ By Lemma \ref{10.1lem1}$(i)$ with $\beta=2$ and $(ii),$
\[\sum_{r=1}^d\left[\mathbb E_\xi\left|\frac{\sum_{s=1}^d\Delta_l^i(s,r)}{M_{0,l-1}(i,r)}\right|^\alpha\right]^{1/\alpha}=o(\rho^{-l})\quad\mathrm{a.s.}
\]
It follows that
\[\sum_{l=m+1}^{n}\sum_{r=1}^d\left[\mathbb E_\xi\left|\frac{\sum_{s=1}^d\Delta_l^i(s,r)}{M_{0,l-1}(i,r)}
\right|^\alpha\right]^{1/\alpha}\leq\sum_{l=m+1}^{\infty}\rho^{-l}=o(\rho^{-m})\quad\mathrm{a.s.}\]
Combining this and (\ref{10.6eq1}), (\ref{10.6eq2}) and (\ref{10.6eq3}), we obtain
\[\left[\mathbb E_\xi\left|\frac{Z_n^i(j)}
     {M_{0,n-1}(i,j)}-W^i\right|^\alpha\right]^{1/\alpha}\leq o(\rho^{-m})+C_i(\xi)\delta^{\,n-m},\]
We now choose $m=\left\lfloor n/2\right\rfloor$ (the integral part of $n/2$), we see that for all $n\geq0$ and $1\leq i,j\leq d,$
\begin{align}\label{10.6eq4}
\left[\mathbb E_\xi\left|\frac{Z_n^i(j)}
     {M_{0,n-1}(i,j)}-W^i\right|^\alpha\right]^{1/\alpha}\leq o(\rho^{-n/2})+C_i(\xi)\delta^{\,n/2}.
\end{align}
Since $\rho>1$ and $\delta\in(0,1)$, we may choose a constant $\rho_1>1$ such that
$1<\rho_1<\min\{\rho^{1/2},\delta^{-1/2}\},$ multiplying (\ref{10.6eq4}) by \(\rho_1^n\), we obtain
\[\begin{aligned}&\rho_1^n\left[\mathbb E_\xi\left|\frac{Z_n^i(j)}
     {M_{0,n-1}(i,j)}-W^i\right|^\alpha\right]^{1/\alpha}\leq o\left[\left(\frac{\rho_1}{\rho^2}\right)^{n}
\right]+C_i(\xi)\left(\rho_1^2\delta\right)^{n}\longrightarrow0\qquad\mathrm{a.s.}
\end{aligned}
\]
This completes the proof.
\end{proof}

\section{Proof of Theorem \ref{thm6}}\label{sec:proof-separation}
The proof consists of two main parts. First, under condition (\ref{EQ22}), Theorem \ref{thm3} implies the exponential convergence of $(W_n^i)$ at rate \(\rho\). Our goal is to show that the normalized population components cannot all converge at the same rate. To this end, we establish a lower bound relating the maximum \(L^\alpha(\mathbb{P}_\xi)\)-error of the normalized components to the largest second-order minors of the products of mean matrices (see (\ref{10.7eq8})). The key idea is to condition on the population at generation two and then isolate the contribution of a single offspring vector of a fixed type by introducing an auxiliary \(\sigma\)-field. By comparing the resulting estimates for different initial types and exploiting the uniform comparability of the rows of the mean matrix products, we obtain the desired lower bound in terms of the second-order minors. Finally, we use the multiplicative property of exterior powers and the subadditive ergodic theorem to determine the asymptotic exponential growth rate of these minors. The condition (\ref{10.7eq9}) then leads to a contradiction if all normalized components are assumed to converge at rate \(\rho\), completing the proof of Theorem \ref{thm6}.
\begin{proof}[Proof of Theorem \ref{thm6}]
By Theorem \ref{thm3}$(i)$, with \(\beta=2\) when \(1<\alpha\leq2\), and Theorem \ref{thm3}$(ii)$ when \(\alpha>2\), together with condition (\ref{EQ22}), we have
$
\rho^n\left(\mathbb{E}_{\xi}|W^i-W_n^i|^\alpha\right)^{1 / \alpha}\rightarrow0 \ \mathrm{a.s.}
$
In particular, \(W_n^i\to W^i\) in \(L^\alpha(\mathbb P_\xi)\), and therefore in \(L^1(\mathbb P_\xi)\). Since \((W_n^i)\) is a martingale under \(\mathbb P_\xi\), we have
\[
\mathbb E_\xi[W^i\mid\mathcal F_k]=W_k^i, \ \ k\geq0.
\]
We next establish the following lower bound: for every \(n\ge3\),
\begin{align}\label{10.7eq8}
& \ \ \ \frac{\displaystyle\max_{r,s,j,t}\left|M_{0,n-1}(r,j)M_{0,n-1}(s,t)-M_{0,n-1}(r,t)M_{0,n-1}(s,j)\right|}{\|M_{0,n-1}\|^2}\nonumber\\
&\le C(\xi)\max_{i,j}\left(\mathbb E_\xi\left|\frac{Z_n^i(j)}{M_{0,n-1}(i,j)}-W^i\right|^\alpha\right)^{1/\alpha},
\end{align}
where $C(\xi)$ a positive and finite random constant. We first express the normalized component error in terms of the population at a fixed generation. By the branching property,
$$\mathbb E_\xi[Z_n^i(j)\mid\mathcal F_2]=\sum_{s=1}^d Z_2^i(s)M_{2,n-1}(s,j).$$
Combining this identity with \(\mathbb E_\xi[W^i\mid\mathcal F_2]=W_2^i\), we have
\begin{align}\label{10.7eq1}
&\mathbb E_\xi\left[
\frac{Z_n^i(j)}{M_{0,n-1}(i,j)}-W^i
\,\middle|\,\mathcal F_2
\right]=
\sum_{s=1}^d Z_2^i(s)
\left[
\frac{M_{2,n-1}(s,j)}{M_{0,n-1}(i,j)}
-
\frac{U_{2,\infty}(s)}
{\lambda_{0,1}U_{0,\infty}(i)}
\right].
\end{align}
Notice that the choice of \(\mathcal F_2\) is important here. It allows us to express the conditional error in terms of the second generation population, while retaining the possibility of isolating the offspring vector of a particle of a fixed type \(r\) in the first generation. Under condition ($\mathbf{A}$), such a particle appears with positive probability for every initial type. This will enable us to use the same \(r\) type offspring distribution when comparing different initial types.

We next isolate the contribution of a single offspring vector in the second generation. Let $\mathcal{G}_1^r=\mathcal F_1\vee\sigma(N_{1,1}^r)$. Given $\xi$, the vectors \((N_{l,1}^r)_{l\geq1}\) are independent of \(\mathcal F_1\). Moreover, \(N_{1,1}^r\) is independent of the remaining offspring vectors. Therefore,
\begin{align*}
& \ \ \ \ \  \mathbb E_\xi[Z_2^i(s)\mid\mathcal G_1^r]-\mathbb E_\xi[Z_2^i(s)\mid\mathcal F_1]\\
&=\mathbf1_{\{Z_1^i(r)\ge1\}}N_{1,1}^r(s)+\sum_{l=2}^{\infty}\mathbf1_{\{Z_1^i(r)\ge l\}}M_1(r,s)-Z_1^i(r)M_1(r,s)\\
&=\mathbf1_{\{Z_1^i(r)\ge1\}}\bigl(N_{1,1}^r(s)-M_1(r,s)\bigr).
\end{align*}
Since $G_1^r\subseteq\mathcal{F}_2,$ taking conditional expectations of (\ref{10.7eq1}) with respect to
\(G_1^r\) and \(\mathcal F_1\), and subtract them, we get
\begin{align*}
& \ \ \ \mathbb E_\xi\left[\frac{Z_n^i(j)}{M_{0,n-1}(i,j)}-W^i
\,|\,\mathcal G_1^r\right]-\mathbb E_\xi\left[\frac{Z_n^i(j)}{M_{0,n-1}(i,j)}-W^i\,|\,\mathcal F_1\right]\\
&=\mathbf1_{\{Z_1^i(r)\ge1\}}\sum_{s=1}^d\bigl(N_{1,1}^r(s)-M_1(r,s)\bigr)\left[\frac{M_{2,n-1}(s,j)}{M_{0,n-1}(i,j)}-\frac{U_{2,\infty}(s)}{\lambda_{0,1}U_{0,\infty}(i)}
\right].
\end{align*}
Let $$a^i_{s,j}=\frac{M_{2,n-1}(s,j)}{M_{0,n-1}(i,j)}-\frac{U_{2,\infty}(s)}{\lambda_{0,1}U_{0,\infty}(i)}.$$
By the triangle inequality, we obtain
\begin{align}\label{10.7eq2}
& \ \ \ \ \ \mathbb P_\xi(Z_1^i(r)\ge1)^{1/\alpha}
\left(\mathbb E_\xi\left|\sum_{s=1}^d\bigl(N_{1,1}^r(s)-M_1(r,s)\bigr)a^i_{s,j}
\right|^\alpha\right)^{1/\alpha}\nonumber\\
&\le2\left(\mathbb E_\xi\left|\frac{Z_n^i(j)}{M_{0,n-1}(i,j)}-W^i\right|^\alpha\right)^{1/\alpha}.
\end{align}
By condition $(\mathbf{A})$, \(M_0(i,r)>0\), and therefore $\mathbb P_\xi(Z_1^i(r)\ge1)>0.$ Thus the probability factor on the left-hand side of \eqref{10.7eq2} is strictly positive.

We now use \eqref{10.7eq2} to compare different initial types. This comparison is the key to obtaining the second order minors.
Fix \(1\leq i,h,j,r\leq d\),
\begin{align}\label{10.7eq3}
& \ \ \ M_{0,n-1}(i,j)\sum_{s=1}^d\bigl(N_{1,1}^r(s)-M_1(r,s)\bigr)a^i_{s,j}-M_{0,n-1}(h,j)\sum_{s=1}^d\bigl(N_{1,1}^r(s)-M_1(r,s)\bigr)a^h_{s,j}\nonumber\\
&=\frac1{\lambda_{0,1}}\left[\frac{M_{0,n-1}(h,j)}{U_{0,\infty}(h)}-\frac{M_{0,n-1}(i,j)}{U_{0,\infty}(i)}\right]
\sum_{s=1}^d\bigl(N_{1,1}^r(s)-M_1(r,s)\bigr)U_{2,\infty}(s).
\end{align}
Taking \(L^\alpha\)-norms on both sides under $\mathbb{P}_\xi$ and applying Minkowski's inequality, we obtain
\begin{align}\label{10.7eq4}
& \ \ \ \frac1{\lambda_{0,1}}\left|\frac{M_{0,n-1}(h,j)}{U_{0,\infty}(h)}-\frac{M_{0,n-1}(i,j)}{U_{0,\infty}(i)}\right|\left(\mathbb E_\xi\left|\sum_{s=1}^d\bigl(N_{1,1}^r(s)-M_1(r,s)\bigr)U_{2,\infty}(s)\right|^\alpha\right)^{1/\alpha}\nonumber\\
&\le M_{0,n-1}(i,j)\left[\mathbb E_\xi\left|\sum_{s=1}^d\bigl(N_{1,1}^r(s)-M_1(r,s)\bigr)a^i_{s,j}\right|^\alpha\right]^{1/\alpha}\nonumber\\
& \ \ \ \ \ +M_{0,n-1}(h,j)\left[\mathbb E_\xi\left|\sum_{s=1}^d\bigl(N_{1,1}^r(s)-M_1(r,s)\bigr)
a^h_{s,j}\right|^\alpha\right]^{1/\alpha}.
\end{align}
We then apply \eqref{10.7eq2} separately to the initial types \(i\) and \(h\),
\begin{align}\label{10.7eq5}
& \ \ \ \frac1{\lambda_{0,1}}
\left|\frac{M_{0,n-1}(h,j)}{U_{0,\infty}(h)}-\frac{M_{0,n-1}(i,j)}{U_{0,\infty}(i)}\right|\left(\mathbb E_\xi\left|\sum_{s=1}^d\bigl(N_{1,1}^r(s)-M_1(r,s)\bigr)U_{2,\infty}(s)\right|^\alpha\right)^{1/\alpha}\nonumber\\
&\le 2\bigl[M_{0,n-1}(i,j)+M_{0,n-1}(h,j)\bigr]\max_{1\le k\le d}\mathbb P_\xi(Z_1^k(r)\ge1)^{-1/\alpha}\max_{1\le k,l \le d}\left(
\mathbb E_\xi\left|\frac{Z_n^k(l)}{M_{0,n-1}(k,l)}-W^k\right|^\alpha\right)^{1/\alpha}.
\end{align}
To proceed, we show that the conditional moment factor on the left-hand side is strictly positive and finite. By (\ref{EQ21}) and (\ref{EQ22}), we have $0<\mathbb E_\xi|W_{1,1}^r-1|^\alpha<\infty \ \text{a.s.}$ Moreover, by the definition of \(W_{1,1}^r\),
\begin{align*}
\left(\mathbb E_\xi\left|\sum_{s=1}^d\bigl(N_{1,1}^r(s)-M_1(r,s)\bigr)U_{2,\infty}(s)\right|^\alpha\right)^{1/\alpha}=\lambda_1U_{1,\infty}(r)\left(
\mathbb E_\xi\left|W_{1,1}^r-1\right|^\alpha\right)^{1/\alpha}.
\end{align*}
The right-hand side is strictly positive and finite.
Consequently, by (\ref{10.7eq5}),
\begin{align*}
& \ \ \ \left|
\frac{M_{0,n-1}(h,j)}{U_{0,\infty}(h)}-\frac{M_{0,n-1}(i,j)}{U_{0,\infty}(i)}\right|\\
&\le C(\xi)\bigl[M_{0,n-1}(i,j)+M_{0,n-1}(h,j)\bigr]\max_{k,l}\left(\mathbb E_\xi\left|\frac{Z_n^k(l)}{M_{0,n-1}(k,l)}-W^k\right|^\alpha\right)^{1/\alpha},
\end{align*}
where \[C(\xi)=\frac{2\lambda_{0,1}\displaystyle\max_{1\le k\le d}\mathbb P_\xi(Z_1^k(r)\ge1)^{-1/\alpha}}{\left(
\mathbb E_\xi\left|\sum_{s=1}^d\bigl(N_{1,1}^r(s)-M_1(r,s)\bigr)U_{2,\infty}(s)\right|^\alpha\right)^{1/\alpha}}
\]
is positive and finite and independent of \(n\). Under condition $(\mathbf{A}),$ Lemma \ref{lem12}$(i)$ provides uniform comparability of the rows of \(M_{0,n-1}\), we get
\begin{align}\label{10.7eq6}
&\max_{i,h,j}
\left|
\frac{M_{0,n-1}(h,j)U_{0,\infty}(i)}
{M_{0,n-1}(i,j)U_{0,\infty}(h)}
-1
\right|
\le
C(\xi)
\max_{i,j}
\left(
\mathbb E_\xi
\left|
\frac{Z_n^i(j)}{M_{0,n-1}(i,j)}-W^i
\right|^\alpha
\right)^{1/\alpha}.
\end{align}
For any \(r,s,j,t\),
\[
\frac{M_{0,n-1}(r,j)M_{0,n-1}(s,t)}
{M_{0,n-1}(r,t)M_{0,n-1}(s,j)}
=
\frac{
\displaystyle
\frac{M_{0,n-1}(r,j)U_{0,\infty}(s)}
{M_{0,n-1}(s,j)U_{0,\infty}(r)}
}{
\displaystyle
\frac{M_{0,n-1}(r,t)U_{0,\infty}(s)}
{M_{0,n-1}(s,t)U_{0,\infty}(r)}
}.
\]
By Lemma \ref{lem12}$(i)$-$(ii),$ the denominator on the right-hand side is uniformly bounded away from zero. It follows from (\ref{10.7eq6}) that
\begin{align}\label{10.7eq7}
&\max_{r,s,j,t}
\left|
\frac{M_{0,n-1}(r,j)M_{0,n-1}(s,t)}
{M_{0,n-1}(r,t)M_{0,n-1}(s,j)}
-1
\right|
\le
C(\xi)
\max_{i,j}
\left(
\mathbb E_\xi
\left|
\frac{Z_n^i(j)}{M_{0,n-1}(i,j)}-W^i
\right|^\alpha
\right)^{1/\alpha}.
\end{align}
Multiplying both sides by the corresponding denominator \(M_{0,n-1}(r,t)M_{0,n-1}(s,j)\), and using
$0<M_{0,n-1}(i,j)\leq\|M_{0,n-1}\|,$ we obtain (\ref{10.7eq8}).

It remains to exploit the restriction on the exponential rate in (\ref{10.7eq9}). The maximum absolute second-order minor of \(M_{0,n-1}\) is equivalent, up to deterministic multiplicative constants, to the norm of its second exterior power. Since exterior powers preserve matrix multiplication, the subadditive ergodic theorem, together with the integrability assumption (\ref{eq27}), shows that the limit appearing in (\ref{10.7eq9}) exists a.s, and is deterministic, with the convention \(\log0=-\infty\). Moreover,
\[
\lim_{n\to\infty}\frac1n\log\|M_{0,n-1}\|=\gamma
\qquad\text{a.s.}
\]
We now prove (\ref{10.7eq10}) by contradiction. Fix an environment for which these limits and (\ref{10.7eq8}) hold. Suppose that
\[
\limsup_{n\to\infty}\rho^n\max_{i,j}\left(\mathbb E_\xi\left|\frac{Z_n^i(j)}{M_{0,n-1}(i,j)}-W^i\right|^\alpha\right)^{1/\alpha}=0.
\]
Since the terms are nonnegative, they converge to zero. It follows from (\ref{10.7eq8}) that
\begin{align}\label{10.7eq12}
\frac{\rho^n}{\|M_{0,n-1}\|^2}\max_{r,s,j,t}\left|M_{0,n-1}(r,j)M_{0,n-1}(s,t)-M_{0,n-1}(r,t)M_{0,n-1}(s,j)\right|
\longrightarrow0.
\end{align}
However, the logarithm of the expression on the left-hand side, divided by \(n\), converges to
\[
\begin{aligned}
\log\rho-2\gamma
+
\lim_{n\to\infty}\frac1n
\log\max_{r,s,j,t}
\left|
M_{0,n-1}(r,j)M_{0,n-1}(s,t)
-
M_{0,n-1}(r,t)M_{0,n-1}(s,j)
\right|,
\end{aligned}
\]
which is strictly positive by (\ref{10.7eq9}). This contradicts (\ref{10.7eq12}), proving (\ref{10.7eq10}). Since there are only finitely many pairs \(i,j\), we have
\[\begin{aligned}\mathbb P\Bigg(\bigcup_{1\leq i,j\leq d}\Bigg\{\limsup_{n\to\infty}\rho^n\left(\mathbb E_\xi\left|\frac{Z_n^i(j)}{M_{0,n-1}(i,j)}-W^i\right|^\alpha\right)^{1/\alpha}>0\Bigg\}\Bigg)=1.\end{aligned}\]
Thus, there exist deterministic indices \(i,j\) such that (\ref{10.7eq11}) holds. This completes the proof.
\end{proof}








\noindent\textbf{Acknowledgements}  

The work has been partially supported by the National Natural Science Foundation of China (Grant no.12271062).

\end{document}